\documentclass[11pt,a4paper,twoside]{article}
\usepackage[inner=27mm,outer=27mm,top=25mm,bottom=26mm,headheight=16pt,headsep=7mm,footskip=11mm]{geometry}
\usepackage{amsmath,amssymb,amsthm,mathtools,graphicx,booktabs}
\usepackage[no-math]{fontspec}
\usepackage{xcolor}
\usepackage[unicode,bookmarksnumbered,bookmarksopen,colorlinks]{hyperref}
\definecolor{ink}{HTML}{142D46}
\definecolor{accent}{HTML}{006763}
\definecolor{quiet}{HTML}{475D6C}
\hypersetup{pdftitle={Counting and displacement of square-lattice self-avoiding walks},
pdfsubject={Two successive folds of a bridge},pdfauthor={ZeHua LU},
linkcolor=accent,citecolor=accent,urlcolor=accent}
\makeatletter
\def\@oddhead{\hbox to\textwidth{\small\color{quiet}\rightmark\hfil\thepage}}
\def\@evenhead{\hbox to\textwidth{\small\color{quiet}\thepage\hfil Counting and displacement of square-lattice self-avoiding walks\quad $\cdot$\quad ZeHua LU}}
\def\@oddfoot{}\def\@evenfoot{}

\renewcommand\section{\@startsection{section}{1}{\z@}{-15pt plus -3pt minus -2pt}{7pt}{\normalfont\large\sffamily\bfseries\color{ink}}}
\renewcommand\subsection{\@startsection{subsection}{2}{\z@}{-11pt plus -2pt minus -2pt}{5pt}{\normalfont\normalsize\sffamily\bfseries\color{accent}}}
\makeatother
\newtheoremstyle{paper}{8pt plus 1pt}{6pt plus 1pt}{\normalfont}{}{\bfseries\color{ink}}{.}{.55em}{\thmname{#1}\thmnumber{ #2}\thmnote{ \normalfont(#3)}}
\theoremstyle{paper}
\newtheorem{main}{Theorem}

\newtheorem{thm}{Theorem}[section]
\newtheorem{lem}[thm]{Lemma}
\newtheorem{prop}[thm]{Proposition}
\numberwithin{equation}{section}
\newcommand{\E}{\mathbb E}
\newcommand{\Prob}{\mathbb P}
\newcommand{\Z}{\mathbb Z}
\newcommand{\ind}{\mathrm{1}}
\newcommand{\diam}{\operatorname{diam}}

\newcommand{\step}[1]{\par\smallskip\noindent{\bfseries\color{ink}#1.}\enspace}
\newcommand{\pic}[4]{\begin{figure}[!htb]\centering
\includegraphics[width=#1\linewidth]{figures/#2.pdf}
\par\medskip\refstepcounter{figure}\label{#3}\begin{minipage}{.96\linewidth}\small\color{quiet}\textbf{Figure \thefigure.}\enspace #4\end{minipage}\end{figure}}
\begin{document}
\setlength{\abovedisplayskip}{8pt plus 2pt minus 2pt}
\setlength{\belowdisplayskip}{8pt plus 2pt minus 2pt}
\thispagestyle{empty}
\begin{center}
{\fontsize{19}{23}\selectfont\bfseries\color{ink}Counting and displacement of\\[2pt]
square-lattice self-avoiding walks\par}
\vspace{5pt}
{\large\color{accent}Two successive folds of a bridge\par}
\vspace{10pt}
{\large ZeHua LU\par}
\smallskip
{\small Independent researcher\quad\texttt{zhouyiqian19@gmail.com}\par}
\end{center}
\medskip
\begin{list}{}{\setlength{\leftmargin}{1.35em}\setlength{\rightmargin}{1.35em}}\item[]
{\small
\textbf{Abstract.}\enspace Let $c_n$ count $n$-step self-avoiding walks from the origin in the square lattice, and let $\mu$ be the connective constant. We prove that
\[
                0\le\log(c_n/\mu^n)\le\exp(C\sqrt{\log n})\qquad(n\ge2).
\]
The classical Hammersley--Welsh bound on this logarithmic correction is $O(\sqrt n)$. Our bound is subpolynomial and holds at every length. The key is to count how many ways a bridge can be folded back on itself without creating an intersection. Reflecting the path between two possible folds creates a descent. The difficulty is to tell which descent we created. A second reflection bounds the number of possibilities. We obtain lower bounds for bridges and polygons at prescribed lengths and an error of at most $n^{-1/2+o(1)}$ in the two-step ratio limit. For each $0<\gamma<1$, the probability of diameter greater than $n\exp(-c_\gamma\sqrt{\log n})$ is at most $\exp(-n^\gamma)$ for all large $n$. For walks forbidding returns at time lags at most $k$, the growth constants satisfy $\log(\lambda_k/\lambda_{k+2})\le k^{-3/2+o(1)}$ along the even integers.\par}
\smallskip
{\small\color{quiet}
\noindent\textit{Keywords.}\enspace Self-avoiding walk, bridge renewal, sub-ballisticity, finite memory.\par
\noindent\textit{MSC 2020.}\enspace Primary 82B41, secondary 60K35.\par}
\end{list}

\section{Introduction}
Take a self-avoiding walk on the square lattice and mark its last visit to the highest row it reaches. If the walk continues, reflect the rest of it in that row. The reflected tail lies strictly above everything that came before, so the new walk is again self-avoiding. Now erase the mark. How many places could we put it back?

This question arises naturally when we try to count walks. Let $c_n$ be the number of nearest-neighbour walks $\omega=(\omega_0,\ldots,\omega_n)$ in $\Z^2$ with $\omega_0=0$ and all vertices distinct. We count ordered step sequences and put $c_0=1$. Cutting after $m$ steps gives $c_{m+n}\le c_m c_n$, whence
\[
 \mu=\lim_{n\to\infty}c_n^{1/n}=\inf_{n\ge1}c_n^{1/n},\qquad
 x=\mu^{-1},\qquad f(n)=\log(c_nx^n)\ge0.
\]
The limit gives $f(n)=o(n)$. How large is $f(n)$? The prediction of Nienhuis \cite{Pol,Nie} is that $f(n)/\log n$ tends to $11/32$. The more precise conjecture $c_n\sim A\mu^n n^{11/32}$ would give a limit for $f(n)-(11/32)\log n$, the same $\log A$ for even and odd lengths.

Hammersley and Welsh \cite{HW} cut a half-plane walk at successive last extrema. The spans of the resulting branches decrease strictly. Counting the possible lists of spans by integer partitions gives $f(n)=O(\sqrt n)$. Hutchcroft \cite[Theorem 1.2]{Hut} used sub-ballisticity to obtain $f(n)=o(\sqrt n)$. On the square lattice, Duminil-Copin, Ganguly, Hammond and Manolescu \cite[Theorem 1.2]{Pol} proved that, for every $0<\delta<1/466$, there are infinitely many $j$ for which $f(n)\le n^{1/2-\delta}$ throughout $[j,j^{4/3}]$.

\begin{samepage}
Arikök, Panagiotis, Pischke and Powell \cite[Section 1.2, p.~3]{AP} use quantitative sub-ballisticity to give an explicit bound $f(n)\le\Psi(n)$ at every length, with $\Psi(n)=o(\sqrt n)$. They do not determine the precise asymptotics of $\Psi$. On the square lattice, Theorem~\ref{main:count} gives $f(n)\le\exp(C\sqrt{\log n})$ for every $n\ge2$. In particular, $f(n)=o(n^\epsilon)$ for every $\epsilon>0$.\par
\end{samepage}

We return to the turn between two successive branches. Even after unfolding, the fact that the branches once avoided each other leaves a constraint on where the turn could have been.

\subsection{The cost of one turn}\label{sec:intro-fold}
A vertical bridge $\beta$ starts strictly below all its other vertices and ends on its highest row. Write $L(\beta)$ for its length and $Y(\beta)$ for its height. Whenever the bridge crosses a horizontal line at half-integer height just once, cut just before the crossing step. An interior cut is a \emph{fold point} if reflecting the rest of the bridge in the horizontal line through the cut gives a self-avoiding walk. Denote the number of fold points by $N(\beta)$.

Our main estimate, Theorem~\ref{th:tail}, says that bridges with many fold points carry very little weight. For every $D>0$ there is a $C=C(D)$ such that, for $H\ge2$,
\begin{equation}\label{eq:opening}
 \sum_{\substack{\beta\ {\rm bridge},\ Y(\beta)\le H\\
                  N(\beta)\ge \exp(C\sqrt{\log H})}}
              \mu^{-L(\beta)}\le H^{-D}.
\end{equation}
Only the height is bounded here. Even a bridge of height one can be arbitrarily long. The estimate holds in the diagonal directions as well. If we restrict the length to at most $m$, we may raise the weight per step from $\mu^{-1}$ to $z_m$ of Section~\ref{sec:red}, uniformly in $m$. We will use this freedom to find many bridges of a prescribed length.

To see what we gain, unfold two consecutive branches of positive length. Their common vertex is now a fold point. Knowing that vertex would recover both branches, so the bridge $\beta$ has at most $N(\beta)$ preimages. Suppose each branch has span at most $2d$. The total critical weight of bridges of this height or less is $O(U_d)$, where $U_d$ is the renewal factor in \eqref{eq:U}. Counting the branches separately gives $O(U_d^2)$. Counting the possible turns in a single bridge instead, we obtain from \eqref{eq:opening} the joint bound
\[
                     U_d E_C(d),\qquad E_C(d)=\exp(C\sqrt{\log(3d)}).
\]
Saving one factor $U_d$ matters most when the walk turns many times. In each of $r$ branches of span in $[d,2d)$ we mark an irreducible bridge. The two ends, the $r$ marks and the $r-1$ turns give, in that order,
\[
                      U_d^2\,U_d^{-r}\,U_d^{\,r-1}=U_d.
\]
Only one power remains, however many turns the walk makes. Ordering the spans of alternate interior branches gives a factorial in the denominator, enough to sum over $r$.

\subsection{Results}
We allow the positive constants $c,C$ to change from line to line and write
\[
             F(t)=\sqrt{\log(3t)},\qquad E_C(t)=\exp(CF(t))\quad(t\ge1).
\]
Let $b_n$ count $n$-step vertical bridges and $p_s$ count unrooted, unoriented simple lattice polygons of perimeter $s$ up to translation.

\begin{main}[Counting at prescribed lengths]\label{main:count}
There exists $C<\infty$ such that for every integer $n\ge2$,
\begin{align}
 0\le f(n)&\le E_C(n),\label{eq:count}\\
 0\le \log(\mu^n/b_n)&\le E_C(n),\qquad
 0\le \log(\mu^{2n}/p_{2n})\le E_C(n),\label{eq:lower}\\
 \left|\log\frac{c_{n+2}}{\mu^2 c_n}\right|&\le n^{-1/2}E_C(n).\label{eq:ratio}
\end{align}
\end{main}

In particular, for every $\epsilon>0$, eventually $\mu^n\le c_n\le\mu^n\exp(n^\epsilon)$. A polynomial bound on $c_n/\mu^n$ would require $f(n)=O(\log n)$. Kesten \cite{Kes} proved the convergence of $c_{n+2}/c_n$ to $\mu^2$. Estimate \eqref{eq:ratio} quantifies convergence within each parity class. It leaves open the one-step ratio limit.

Write $\Prob_n$ for the uniform law on $n$-step self-avoiding walks and $\diam\omega=\max_{i,j}\|\omega_i-\omega_j\|_\infty$. Duminil-Copin and Hammond \cite[Theorem 1.1]{DCH} proved exponential decay for displacements at every fixed positive speed. Arikök, Panagiotis, Pischke and Powell \cite[Theorem 1.2 and Corollary 1.3]{AP} obtained quantitative bounds, including a displacement threshold of $n/\exp(c\log^* n)$, where $\log^*$ denotes the iterated logarithm. In a given norm the diameter is within a factor of two of the maximal distance from the origin.

\begin{main}[Quantitative sub-ballisticity]\label{main:speed}
For each $0<\gamma<1$ there is $c_\gamma>0$ such that, for all sufficiently large $n$,
\begin{equation}\label{eq:speed}
          \Prob_n\{\diam\omega>n e^{-c_\gamma\sqrt{\log n}}\}\le e^{-n^\gamma}.
\end{equation}
For all sufficiently small fixed $v>0$,
\[
 \limsup_{n\to\infty} n^{-1}\log\Prob_n\{\diam\omega>vn\}
             \le-\exp\{-C\log^2(1/v)\}.
\]
\end{main}

How much does a walk gain by being allowed to forget its distant past? Suppose that it may revisit a vertex only after more than $k$ steps. Write $w_k(n)$ for the number of such $n$-step walks and $\lambda_k=\inf_{n\ge1}w_k(n)^{1/n}$ for their growth constant, which exists by submultiplicativity. Bipartiteness gives $\lambda_{2j+1}=\lambda_{2j}$. Since $\mu\le\lambda_k\le c_k^{1/k}$, we have $\lambda_k\downarrow\mu$.

\begin{main}[Finite memory]\label{main:memory}
For all integers $n\ge1$ and $k\ge2$,
\begin{equation}\label{eq:memory}
 0\le\log\big(w_k(n)\lambda_k^{-n}\big)\le E_C(\min(k,n)).
\end{equation}
For even $k\ge2$ and integers $1\le h\le k/2$,
\begin{equation}\label{eq:pressure}
 0\le\log(\lambda_k/\lambda_{k+2h})\le h k^{-3/2}E_C(k).
\end{equation}
\end{main}

The first estimate is uniform in the length of the walk. The second measures the change in growth rate at each even memory length. Summing it with $h=1$ gives only $k^{-1/2+o(1)}$, weaker than the direct bound $\log(\lambda_k/\mu)\le E_C(k)/k$ from \eqref{eq:count}.

\subsection{Plan of the proof}
Section~\ref{sec:red} derives the counting bound from the fold-point estimate. Sections~\ref{sec:geom} and~\ref{sec:many} prove the estimate. The two reflections in Figures~\ref{fig:fold} and~\ref{fig:second} address different questions. First, can we fold at two cuts without creating an intersection? Second, how many descents in the resulting bridge could have been created in this way? Section~\ref{sec:fixed} treats prescribed lengths and the ratio estimate.

The link with displacement is less direct. The same estimate on turns limits the number of descents needed to cover all the interior lines of an irreducible bridge. In Sections~\ref{sec:slow} and~\ref{sec:swap} this forces two diagonal cuts in a fast, narrow bridge. Interchanging the coordinate increments between them would produce more bridges with large horizontal displacement than their total weight permits. Sections~\ref{sec:mem} and~\ref{sec:window} return to counting, now inside a finite memory window. Section~\ref{sec:discuss} describes what would suffice for sharper asymptotics.

\section{From two consecutive branches to one marked bridge}\label{sec:red}
\subsection{Coordinates and cuts}
We draw the height coordinate $X$ horizontally, increasing to the right, and the transverse coordinate $V$ vertically. If $(x_1,y)$ are the usual lattice coordinates, we use either
\[
                  (X,V)=(y,x_1)\qquad\text{or}\qquad (X,V)=(y+x_1,y-x_1),
\]
and their images under symmetries of the lattice. In the latter representation the vertices satisfy $X\equiv V\pmod2$ and the steps are $(\pm1,\pm1)$. Both embeddings are planar. In particular, two edges that meet have a vertex in common.

A nonempty walk is a \emph{bridge} if $0<X_i\le X_n$ for $1\le i\le n$, where $X_i=X(\omega_i)$. Its height is $Y=X_n$. Call $X=a+1/2$ \emph{line $a$}. A line crossed exactly once by the bridge is a \emph{single-crossing line}. The crossing is to the right. Its initial vertex is the cut associated with the line. Line $0$ gives the root cut. Include the endpoint as a final cut.

Cutting at every such place divides the bridge into \emph{irreducible bridges}, which we shall usually call pieces. To see why the decomposition is unique, observe that the path up to a cut lies to the left of its line and the rest lies to the right. The portion between any two cuts, translated to start at zero, is therefore a bridge. Its single-crossing lines are precisely the original ones in the corresponding range. We call such a portion a \emph{subbridge}, allowing the whole bridge. Conversely, any ordered sequence of pieces concatenates to a bridge whose decomposition is that sequence.

At an interior cut on level $a$, reflect the suffix in $X=a$. The axis of reflection passes through a vertex, half a unit before the crossing line. If the resulting path is simple, the cut is a fold point. A fold that works on the entire bridge also works on any subbridge containing the cut in its interior. The converse need not hold, since a longer path offers more opportunities for an intersection.

\subsection{Critical and truncated weights}
Let $\mathcal I$ be the set of pieces for a fixed choice of coordinates. For $0<z<x$, unique decomposition gives
\[
    \sum_{r\ge0}\left(\sum_{\xi\in\mathcal I}z^{L(\xi)}\right)^r
                       \le\sum_{n\ge0}c_nz^n<\infty.
\]
Letting $z\uparrow x$ shows that $\sum_{\xi\in\mathcal I}x^{L(\xi)}\le1$. We recall why equality holds.

Consider a strict half-plane walk, so $X_i>0$ for $i>0$. Cut at its last visit to the highest level. On the remaining path cut at the last visit to the lowest level, and continue in this way, alternating maxima and minima. After translation and reflection as needed, each branch is a bridge. Taking the last visit ensures that the next branch cannot return to the level at which the preceding one started. The spans are strictly decreasing, and the ordered list of bridges determines the walk.

If the critical weights of the pieces summed to less than one, the total critical weight of nonempty bridges would be finite. Denote the weight at height $j$ by $u_j$. The total weight of strict half-plane walks would then be bounded by $\prod_{j\ge1}(1+u_j)\le\exp(\sum_j u_j)<\infty$. Cut an arbitrary walk at its first minimum. Read the first part backwards and prepend one fixed step of height increment one to the second part. This gives two strict half-plane walks from which the original walk is recovered. Thus $\sum c_nx^n$ would be finite, contrary to $c_nx^n\ge1$.

Set $z_\infty=x$. For integer $m\ge2$, define $z_m$ by
\[
               \sum_{\xi\in\mathcal I:\,L(\xi)\le m}z_m^{L(\xi)}=1 .
\]
The polynomial is strictly increasing on the positive axis and there is a one-step piece, so $x\le z_m\le1$. We have a probability law
\[
          Q_m(\xi)=z_m^{L(\xi)}\ind_{\{L(\xi)\le m\}},\qquad Q=Q_\infty .
\]
For independent pieces of law $Q_m$, successive partial sums of heights are strictly increasing. They visit a given positive integer at most once. Restricting further to total length at most $m$ gives
\begin{equation}\label{eq:height}
            \sum_{\beta:\,Y(\beta)=j,\ L(\beta)\le m} z_m^{L(\beta)}\le1 .
\end{equation}
The same argument works for lengths. It is worth keeping the two restrictions separate. We sample pieces of length at most $m$, but in \eqref{eq:height} we also restrict the \emph{whole} bridge to length at most $m$. Folding can change the pieces, while the total length stays fixed.

\begin{thm}[Fold-point tail bound]\label{th:tail}
For every $D_0>0$ there is $C=C(D_0)$ such that, for either coordinate system, all $m\in\{2,3,\ldots\}\cup\{\infty\}$ and all $H\ge2$,
\begin{equation}\label{eq:tail}
 \sum_{\substack{\beta\ {\rm bridge},\ Y(\beta)\le H,\ L(\beta)\le m\\
                            N(\beta)\ge E_C(H)}}z_m^{L(\beta)}
                    \le H^{-D_0}.
\end{equation}
\end{thm}

We first deduce the counting estimate. The proof of Theorem~\ref{th:tail} occupies Sections~\ref{sec:geom} and~\ref{sec:many} and uses only the geometry of bridges, preservation of length and \eqref{eq:height}.

\subsection{What we save at a turn}
For an integer $d\ge1$ put
\begin{equation}\label{eq:U}
         p_d(\xi)=\min(1,Y(\xi)/d),\qquad
         U_d=(\E_{Q_m}p_d)^{-1}\in[1,d].
\end{equation}
We suppress the dependence on $m$. For fixed $a\ge1$, the total product weight of all strings of pieces of height at most $ad$ in total, including the empty string, is at most
\begin{equation}\label{eq:sumU}
    e^a\sum_{r\ge0}(\E_{Q_m} e^{-Y/d})^r\le C_a U_d.
\end{equation}
Indeed, multiply each weight by $e^{a-\sum Y_i/d}\ge1$ and use $1-e^{-t}\ge(1-e^{-1})\min(t,1)$.

Consider two bridges of height at most $ad$ each and combined length at most $m$. The first runs to the right. The second runs to the left from the endpoint of the first. Require the concatenation to be simple and allow either bridge to be empty. Denote the total weight of these ordered pairs by $J_d(a)$. Separate summation gives $O_a(U_d^2)$. We claim
\begin{equation}\label{eq:joint}
                         J_d(a)\le U_d E_{C_a}(d).
\end{equation}
When both bridges are nonempty, unfold the second to the right. We now have a bridge of height at most $2ad$ with a marked fold point. Cutting there recovers the two branches. Thus each bridge enters the sum at most once per fold point. If it has fewer than $E_C(2ad)$ fold points, we can use this threshold times the bound in \eqref{eq:sumU}. For the remaining bridges we use the crude bound $N(\beta)\le2ad$. Their total weight is at most $(2ad)^{-3}$ by \eqref{eq:tail}. Formula \eqref{eq:sumU} also covers pairs with an empty branch, proving \eqref{eq:joint}. The operation preserves combined length, so the same estimate holds uniformly at the truncated weights.

\subsection{Ordering alternate branches}
Group successive branches of a strict half-plane walk according to their spans in $[d,2d)$, $d=1,2,4,\ldots$. Those in one interval occur consecutively. Fix a nonempty group of $r$ branches. The original walk has length at most $m$. Mark one piece in each branch with weight $p_d(\xi)$. The sum of the marking weights on each branch is at least one, since its height is at least $d$.

Each branch now consists of a left string, a marked piece and a right string. At a junction retain the mutual avoidance and combined length bound for the right string of one branch and the left string of the next. Drop all other avoidance tests and all length bounds shared by different factors. Each marked piece contributes $U_d^{-1}$. The two outer strings each contribute at most $C U_d$. Each interior junction contributes at most \eqref{eq:joint}. The factors involve disjoint sets of pieces. Before imposing any order on the heights the bound is
\[
            (CU_d)^2\,U_d^{-r}\big(U_d E_C(d)\big)^{r-1}.
\]

\pic{.94}{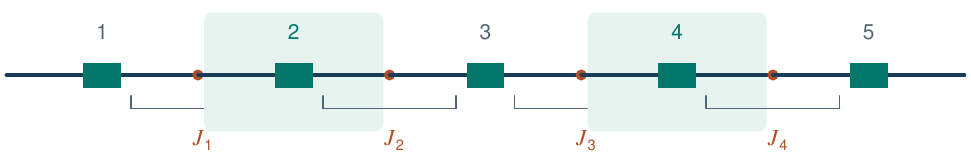}{fig:seams}{Five branches. Each square marks a piece. The two strings between consecutive squares form a single junction factor. Branches 2 and 4 each use their own mark and two junctions. Their sets of factors are disjoint.}

We have kept a dependence between neighbours. How much of the ordering of the spans can we still use? Normalize each factor separately and take the product of the resulting probability measures. Under this law the heights of the even-numbered interior branches are independent and identically distributed. Each uses its own mark and the appropriate string from each of two adjacent junctions. No two selected branches use the same junction. Reflection makes the law of the ordered pair of strings the same at every junction. It is here that dropping the other avoidance constraints pays off.

Let $q=\lfloor(r-1)/2\rfloor$. The original walk requires the selected heights to decrease strictly, an event of probability at most $1/q!$. The $q!$ strict orders are disjoint and equiprobable, even when ties have positive probability. Thus the contribution of this span interval, including the empty case, is bounded by
\begin{equation}\label{eq:sort}
 1+C U_d\sum_{r\ge1}\frac{T^r}{\lfloor(r-1)/2\rfloor!}
        =1+C U_d(T+T^2)e^{T^2},\qquad T=E_C(d),
\end{equation}
after increasing constants. Its logarithm is at most $E_{C'}(d)$. The groups occur in decreasing order of span, with orientations fixed by the branch indices. We may therefore multiply these bounds after discarding the constraints between groups.

Finally split an ordinary walk at its first minimum and add one step as above. If $n+1\le m$, each arm uses at most $1+\lfloor\log_2(n+1)\rfloor$ span intervals. The extra step costs $z_m^{-1}\le\mu$. We obtain
\begin{equation}\label{eq:uniform}
                    \log(c_n z_m^n)\le E_{C_1}(n),\qquad 1\le n<m .
\end{equation}
Taking $m=\infty$ proves \eqref{eq:count} subject to Theorem~\ref{th:tail}. The finite values of $m$ will give lower bounds at prescribed lengths in Section~\ref{sec:fixed}.

\section{The geometry of two successive folds}\label{sec:geom}
\subsection{Descents and witnesses}
The \emph{sign} of a fold point is the $V$-increment of the incoming step. In axial coordinates this step must be vertical in our drawing. Otherwise folding would immediately retrace it. In diagonal coordinates the incoming and outgoing steps must have the same $V$-increment, for the same reason. Thus the sign is always $+1$ or $-1$.

In a bridge $Z$, a \emph{descent} consists of two times $i<j$ with $t=X_i>u=X_j$ and
\begin{equation}\label{eq:drop}
 \begin{array}{ll}
 X_q\le t &(q\le i),\\
 u\le X_q<t &(i<q\le j),\\
 X_q>u &(q>j).
 \end{array}
\end{equation}
We call $t$ the peak, $u$ the trough and $\delta=t-u$ the drop. To \emph{straighten} the descent, reflect $[i,j]$ in $X=t$ and translate the rest of the path to the right by $2\delta$. The three parts, omitting the initial vertex of each of the last two, lie in
\[
                  X\le t,\qquad t<X\le t+\delta,\qquad X>t+\delta.
\]
They form a bridge of the same length. If $j$ is not the endpoint, lines $t$ and $t+\delta$ are single-crossing lines of this bridge. If both cuts are fold points of the same sign, we assign that sign to the descent.

A \emph{left witness} is a line $w$, $u\le w<t$, crossed just once by the prefix ending at $i$. A \emph{right witness} has the same property for the suffix starting at $j$. A witness need only be crossed once on the indicated side of the descent.

\begin{lem}[Locating a descent]\label{lem:loc}
Suppose two descents in the same bridge each have a left witness whose index belongs to the other descent's interval $[u,t)$. Then the descents coincide. The same holds for two right witnesses.
\end{lem}
\begin{proof}
Suppose $i<i'$. The prefix bound at $i'$ gives $t'\ge t$, so the strict upper bound on $(i,j]$ forces $i'>j$. The second left witness was crossed to the right by time $i$ and to the left by time $j$, a contradiction. For right witnesses, the first was crossed to the right between $j$ and $i'$ and back to the left by $j'$. Interchanging the roles excludes $i'<i$. Once $i$ is known, $j$ is the last minimum of the suffix starting at $i$.
\end{proof}

\subsection{One reflection, used twice}
Two cuts may each admit a fold. What happens if we reflect just the part between them? It becomes a descent, and we must check that the two outer parts do not meet. We shall face the same question when we start with two descents and make a larger one. A single planar argument covers both cases.

In a bridge $Z$ of height $h$ take two descents of the same sign, with times $i<j<k<l$ and successive levels $t,u,T,U$. We also allow both descents to degenerate to fold points of the same sign. In that case $i=j$, $k=l$, $t=u$ and $T=U$. In both cases assume $D=U-t>0$ and put
\begin{equation}\label{eq:variables}
       \delta=t-u,\quad\Delta=T-U,\qquad
       s=t+\delta,\quad v=t-D,\quad a=v-\Delta.
\end{equation}
Keep all times and transverse coordinates unchanged, and set
\begin{equation}\label{eq:fold}
 X'_q=\begin{cases}
 X_q & q\le i,\\
 2t-X_q & i\le q\le l,\\
 X_q-2D & q\ge l .
 \end{cases}
\end{equation}
The formulas agree at the joins. If $i,l$ are known, then $D=X'_i-X'_l$ is known, so the operation can be undone. In the new path the levels at $i,j,k,l$ are $t,s,a,v$, respectively.

\pic{.97}{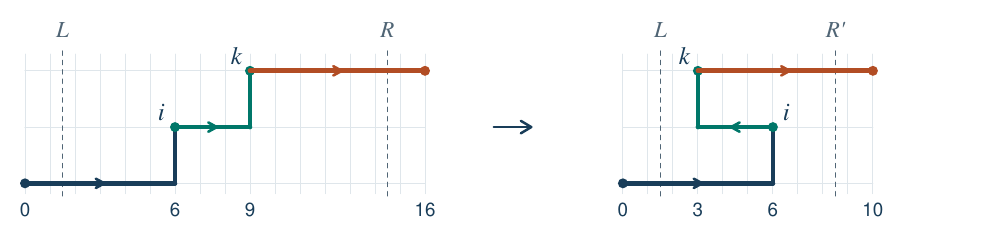}{fig:fold}{First fold. The cuts at levels $6$ and $9$ become the ends of a descent from $6$ to $3$. The green segment is reflected and the orange suffix moves six units to the left. The dashed lines are the guards.}

\begin{lem}[Paired reflection]\label{lem:geom}
Suppose there are single-crossing lines $L,R$ satisfying
\begin{equation}\label{eq:guards}
            2t-h\le L\le a-2,\qquad 2D+s+2\le R\le2U-1 .
\end{equation}
Then \eqref{eq:fold} gives a bridge of the same length. The two lines become single-crossing lines $L,R-2D$, and $j,k$ form a descent with peak $s$ and trough $a$. The operation can be performed simultaneously on pairs with disjoint, ordered guard intervals $[L,R]$.
\end{lem}

\pic{.97}{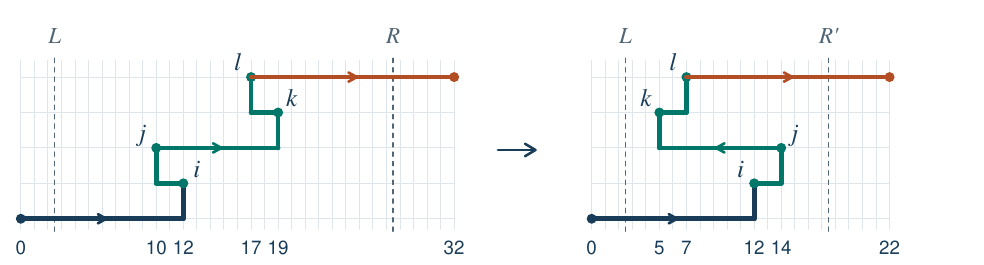}{fig:second}{Second fold. The small descents have levels $(12,10)$ and $(19,17)$. Reflecting from $i$ to $l$ gives a descent from $14$ to $5$ between $j$ and $k$. The inverse problem is to locate the inner times $j,k$ before recovering the outer times $i,l$.}

\begin{proof}
The inner inequalities in \eqref{eq:guards} fit the reflected segment between the two guards. Why do we need the outer inequalities as well? They let us follow two arcs of the walk far enough to see that they separate the outer parts of the path.

\step{Two simple paths}
Straighten only the first descent and fold at the new cut of level $s$. Call this path $P$. It is simple by the definition of the sign of a descent. Up to time $l$ it agrees with the proposed image. Indeed, between $i$ and $j$ the new coordinate is $2t-X_q$, and after $j$ it is $2s-(X_q+2\delta)=2t-X_q$.

Next straighten only the second descent, fold at level $T$, and reflect the entire result in $X=t$. Call the resulting simple path $P'$. It agrees with the proposed image from time $i$ onwards. Its coordinate up to $l$ is $2t-X_q$ and thereafter is $2t-2T+X_q+2\Delta=X_q-2D$. In the degenerate case simply omit both straightening operations.

The prefix through $l$ and the suffix from $i$ are thus simple, separately. The only possible new intersection is between the outer pieces
\[
                 A=Z'[0,i],\qquad C=Z'[l,|Z|],
\]
where $Z'$ denotes the proposed image. Since $A$ lies in $X\le t$ and $C$ in $X\ge v$, any intersection lies in the closed strip $v\le X\le t$.

\step{The side containing the prefix}
We may suppose both signs positive by reflecting in the transverse coordinate. Choose common top and bottom boundaries far from both paths. A simple arc joining the left and right sides of a rectangle and otherwise in its interior separates it into an upper and a lower component, by the Jordan curve theorem.

Follow $P$ forwards from $j$ until the first hit of $X=L+1/2$. Extend the arc at $j$ by a horizontal segment of length $1/4$ to the right. This gives a crosscut $J_L$ of the rectangle with vertical sides $L+1/2$ and $s+1/4$. In fact $X(P_q)<s$ for $q>j$, and $P$ ends at $2t-h\le L$. The short extension lies beyond the supporting line of the path.

From the crossing of line $L$ up to $j$, the preceding path stays inside this rectangle and misses the crosscut except at $j$. To identify its component, look at the last step into $j$. In axial coordinates it enters from below. In diagonal coordinates it enters from the lower left, while the next step leaves to the upper left. In either case the incoming arc is on the lower side. By simplicity it cannot change sides. Before the crossing of line $L$, the prefix cannot reach $X=v$. This puts the part of $A$ in the strip below $J_L$, apart from a possible shared endpoint at $j$.

\step{The other side of the path}
Follow $P'$ backwards from $k$ to the first hit of $X=R+1/2-2D$. Extend the arc at $k$ by $1/4$ to the left. This gives a crosscut $J_R$ between $a-1/4$ and $R+1/2-2D$. Indeed, the backwards path has coordinate $2t-X_q\ge a$ and ends at $2t$, beyond the right wall by \eqref{eq:guards}. It may return to $X=a$ many times. Moving the wall a quarter unit outwards makes all these contacts interior points of the rectangle.

From $k$ to the translated right guard the path stays strictly to the right of $a$ after leaving $k$ and does not meet the crosscut again. In axial coordinates it enters $k$ from below and leaves to the right. In diagonal coordinates it enters from the lower right and leaves to the upper right. It therefore lies above $J_R$. After the guard crossing it cannot return to the strip.

\step{Comparing the two crosscuts}
We have placed the prefix below one arc and the suffix above another. To conclude, we need to know that these two notions of side agree. Although the rectangles differ, their crosscuts coincide throughout the \emph{open} strip $v<X<t$. Both contain the entire image segment from $j$ to $k$, whose levels lie in $[a,s]$. The extension of $J_L$ beyond $k$ stays in $X\le v$, since the original levels from $k$ onwards are at least $U$. The extension of $J_R$ before $j$ stays in $X\ge t$, since the original levels up to $j$ are at most $t$.

For a point of the open strip off both arcs, perturb the point slightly so the vertical ray upwards misses all vertices and vertical edges. The parity of intersections up to the common top boundary decides on which side the point lies. The ray sees exactly the same intersections for the two crosscuts. A common point of $A$ and $C$ cannot be the vertex at $j$ or $k$, since the two auxiliary paths are simple. For the same reason it lies on neither arc. Even if it lay on $X=v$ or $X=t$, we could move it slightly into the open strip without changing either side. It would then be below one crosscut and above the other, a contradiction.

\step{The new bridge}
The original portion $[i,l]$ has levels in $[u,T]$, so its image lies in $[a,s]$, strictly between the new guards. The portion to the left is unchanged and the portion to the right is translated. Hence the root remains the unique minimum and the endpoint is still a maximum. Up to $j$ the new levels are at most $s$, on $(j,k]$ they lie in $[a,s)$, and after $k$ they exceed $a$. This proves \eqref{eq:drop}. In diagonal coordinates the reflection and the even translation preserve the parity sublattice. For several pairs, perform the construction within each guard interval in the original coordinates and concatenate the resulting portions, translating each by the cumulative displacement of the preceding ones.
\end{proof}

\step{An image with two preimages}
Represent a staircase by a list of horizontal coordinates. Start at the first coordinate, walk horizontally to the next one, take a unit step upwards, and repeat, stopping after the final horizontal run. Consider
\[
 \begin{array}{rcl}
 (0,5,6,16,15,20)&\xrightarrow{\ (5,6)\ }&(0,5,4,14,13,18),\\
 (0,5,4,14,15,20)&\xrightarrow{\ (14,15)\ }&(0,5,4,14,13,18).
 \end{array}
\]
The labels give the chosen fold levels. All vertical steps go up, so a single fold at any indicated cut preserves simplicity. The guards may be taken as $(2,9)$ and $(10,18)$, respectively. Both outputs are the same 26-step walk. The first construction created the descent on the left and the second created the one on the right. Looking at the resulting walk, how could we tell which descent to straighten? In this example we cannot. We can, however, hope to bound the number of possible answers.

\subsection{Recovering the four times after the second fold}
Assume now that both drops belong to $[d,2d)$. We impose two further conditions.
\begin{itemize}
\item On straightening either small descent alone, every subbridge of the resulting bridge, including the whole, has at most $N$ fold points.
\item We have $R-2D-a>2d$, and there is a single-crossing line $W$ of the original bridge with $L<W<t$ and $W\ge a$.
\end{itemize}
After reflection, line $W$ is still crossed just once up to time $j$, since $[i,j]$ now lies in $X\ge t$. It is a left witness for the new descent.

\begin{lem}[Multiplicity of the second fold]\label{lem:decode}
Fix the output. Suppose that the witness $W$ of every possible preimage lies in the interval $[a,s)$ of every other possible preimage. There are at most $N^2$ marked preimages. For $p$ separated pairs the bound is $N^{2p}$ if this condition holds at each stage after the earlier pairs have been restored.
\end{lem}
\begin{proof}
Lemma~\ref{lem:loc} determines the inner times $j,k$. The common prefix up to $j$ is the subbridge ending at the cut of level $s$ in the bridge obtained by straightening the first descent alone. Time $i$ is a fold point in this prefix, giving at most $N$ choices.

The other end is more delicate. We do not know which line served as the right guard $R$. For each possible preimage, the segment from $k$ to the cut of the translated right guard is a translate of a subbridge obtained by straightening the second descent alone. It starts at the cut of level $T$ and has $l$ as a fold point. Choose the earliest such guard cut among all possible preimages and write $e$ for its time.

The common segment $[k,e]$ has height $R-2D-a>2d$ in the preimage attaining this earliest time. In every preimage the image segment from $k$ to $l$ rises by at most $\Delta<2d$ above level $a$ at any time. Thus $e$ is strictly later than every possible $l$. Each of these $l$ remains a fold point on restriction to $[k,e]$. The preimage attaining $e$ guarantees that this one common subbridge has at most $N$ fold points. This gives the second factor $N$.

Knowing $i,l$ inverts \eqref{eq:fold}. With several pairs, undo the leftmost one first. All later changes are beyond the current right guard. They leave the two common segments unchanged and preserve the lower bound on the suffix in \eqref{eq:drop}. The bounds therefore multiply.
\end{proof}

\section{The fold-point tail bound}\label{sec:many}
Fix a large integer $H$. Throughout the proof we give each bridge $\beta$ of height at most $H$ and length at most $m$ weight $z_m^{L(\beta)}$. We allow $m=\infty$.

Imagine trying to undo the first fold in the example of Section~\ref{sec:geom}. There were two plausible descents. For a general bridge the number of possibilities may be much larger. How much ambiguity can we afford?

Suppose the bridge has $N$ fold points. We shall find an interval in which there are nearly $N^2$ ways to choose two of them. If we can narrow the search for the resulting descent to little more than $N$ possibilities, we gain nearly a factor $N$ in the count. With $N$ of order $\exp(C\sqrt{\log H})$, repeating this argument about $\sqrt{\log H}$ times gives a power of $H$.

If too many descents remain, we can choose two of \emph{them} and fold again. Lemma~\ref{lem:decode} leaves at most $N^2$ ways to recover the pair. The very abundance of descents that made the first fold hard to undo gives us many more than $N^2$ choices for the second. We deal with these exceptional images first.

\begin{samepage}
\step{The five parameters}
Let $A>D_0+1300$ be a fixed integer. Choose
\begin{equation}\label{eq:par}
 \begin{aligned}
 b&=\lceil\sqrt{\log_2(4H)}\rceil, &\ell&=\lceil b\log_2 b\rceil,\\
 N&=2^{Ab}, &Q_*&=N2^{-500b},\qquad M=N2^{100b}.
 \end{aligned}
\end{equation}
\begin{center}
\small
\begin{tabular}{@{}p{.12\linewidth}p{.81\linewidth}@{}}
\toprule
\textbf{Symbol}&\textbf{Role in the proof}\\
\midrule
$b$ & Number of first folds. The locations of all $b$ intervals will take $O(b^2)$ bits to record.\\[3pt]
$\ell$ & Depth searched in a dyadic subtree to find many occupied cells at one scale.\\[3pt]
$N$ & Threshold for the number of fold points. Minimality gives the bound $N$ on proper subbridges.\\[3pt]
$Q_*$ & Minimum number of local choices for \emph{each} of the two cuts in a first fold.\\[3pt]
$M$ & Threshold for exceptional multiplicity, measured by candidate descents at a fixed scale.\\
\bottomrule
\end{tabular}
\end{center}
\end{samepage}
For the moment it is enough to remember $Q_*<N<M$ and the two ratios
\[
            \frac{Q_*^2}{M}=2^{(A-1100)b},\qquad
            \frac{M}{N}=2^{100b}.
\]
The first ratio compares the number of pairs with the number of candidates at one scale. On an exceptional image, the large ratio $M/N$ allows us to discard many candidates to make room for the second fold. We break ties by fixed rules throughout. Only marked choices count towards multiplicity.

\subsection{Finding many small intervals inside a larger one}\label{sub:tree}
Bisect a half-open interval containing $2^q$ consecutive integers down to unit cells. For a given set of integer points, call a node \emph{heavy} if it contains at least $K\ge2$ points.
\begin{lem}\label{lem:tree}
Suppose that below any node, at each fixed distance of at most $s$ generations, there are fewer than $P$ heavy descendants. Then the total number of points is at most
\[
                        2K(q+1)P^{\lceil q/s\rceil+1}.
\]
\end{lem}
\begin{proof}
If the root is light there is nothing to prove. Observe the tree every $s$ generations. At each observation the number of heavy nodes increases by a factor of at most $P$. At any intermediate level the same bound applies relative to the last observation. Every point eventually leaves the heavy nodes, since a unit cell contains at most one point. Charge it to its last heavy ancestor. The two light children of any such ancestor, if present, receive fewer than $2K$ points together. Sum over the $q+1$ levels.
\end{proof}

Several times we shall need two points far enough out on either side of a cluster to serve as guards. The following simple selection will give us that room. Suppose their minimum spacing is at least $r$ and their span is at most $Br$. Set the two extreme points aside. Cover the others by $O(1+\log B)$ intervals, each of length at most one fortieth of its distance to either extreme. To do so, group points according to the nearer extreme and their distance $[2^jr,2^{j+1}r)$ from it. Divide each such interval into forty equal parts, intersecting with the appropriate half of the original interval. We call retaining the most populated part an \emph{interior selection}.

\subsection{Second folds and exceptional images}\label{sub:exceptional}
Which descents could we have made in a first fold? We need only necessary conditions. Fix a power of two $d$ and call a signed descent a \emph{candidate at scale $d$} if it has the following properties.
\begin{enumerate}
\item Its drop $\delta$ lies in $[d,2d)$. On straightening it alone, every subbridge of the result has at most $N$ fold points.
\item It has a left or right witness $w$ with $\min(w-u,t-w)\ge 2^{-3b}d$.
\item The whole bridge has a single-crossing line within $2^{3b}d$ of its peak $t$, measured by line index.
\end{enumerate}
The two lines play different roles. The witness helps us distinguish nearby descents. The line in condition 3 crosses the entire bridge just once, so we can borrow it as a guard or witness when folding a different pair. A bridge of height $h$ is \emph{exceptional} if for some $d\in\{1,2,4,\ldots\}$ with $h/d\le 2^{2\ell}$ it has more than $M$ candidates at scale $d$.

\begin{lem}\label{lem:rare}
The total weight of exceptional bridges is at most $2^{-10b^3}$.
\end{lem}
\begin{proof}
\step{Separate the peaks}
Fix a scale witnessing exceptionality. At least $M/4$ candidates have the same sign and the same side for their witness. Sort the candidates by peak $t$ and drop $\delta$, dividing each axis into bins of width
\[
                 w_0=\max(1,\lfloor 2^{-3b}d/10\rfloor).
\]
For two candidates in the same pair of bins the differences in both peak and trough are less than the margin in condition 2. For width one the two parameters agree exactly. Hence each witness lies in the other descent's interval, and Lemma~\ref{lem:loc} allows at most one candidate per pair of bins.

Put $g=2^{5b}d$. In any interval of peak levels of length $2g$ the number of candidates is bounded by
\[
               C(1+g/w_0)(1+d/w_0)\le C2^{11b}.
\]
Retain a candidate and delete all others at distance less than $g$ from its peak, repeating until none remain. At least $N2^{80b}$ candidates survive. Their positions $\lfloor t/g\rfloor$ are distinct. In order of increasing peak they occur in disjoint time intervals. Indeed, a higher peak can occur neither before the lower peak nor during its descent, by \eqref{eq:drop}.

\step{Finding room for a second fold}
The integer positions lie in $[0,2^{2\ell+1})$. Apply Lemma~\ref{lem:tree} with
\[
            q=2\ell+1,\quad s=b,\quad P=b^{10},\quad K=N2^{70b}.
\]
Its upper bound would be $N2^{70b+O((\log b)^2)}$, too small. Hence some dyadic interval has, at a common depth at most $b$ below it, at least $b^{10}$ bins containing at least $N2^{70b}$ candidates each. Return to the units of height and denote the bin width by $z$. We have $z\ge g$ and the parent interval has length at most $2^b z$.

Our next task is to leave room for the guards. Keep every hundredth of these bins in spatial order, so that their centres are at least $100z$ apart. Make one interior selection and partition the retained centres in order into $p=b^2$ consecutive groups of sizes differing by at most one. Within each group reserve its two extreme centres $\lambda,\rho$ and make a second interior selection. Each selection loses at most a factor $O(b)$, so at least $c b^6$ centres remain per group.

Among the remaining centres we can find
\[
              \omega<\tau<\sigma,\qquad 8(\tau-\omega)\le\sigma-\tau .
\]
Otherwise, applying the reverse strict inequality to the leftmost, second and rightmost centres shows that deleting the leftmost reduces the span by a factor less than $8/9$. The original span is at most $2^b z$ and the last nonzero span at least $100z$, allowing only $O(b)$ deletions.

\step{Check the guards and the common witness}
In each group we have set aside five bins. The outer two, centred at $\lambda$ and $\rho$, give the guards $L,R$. The bin at $\omega$ gives the witness $W$. In each of these three bins fix one candidate and take the line supplied by condition 3. Only now do we choose the two descents to fold, one freely in each of the bins at $\tau$ and $\sigma$. Thus even before we choose the descents we know where to look for a witness.

Write $G=\sigma-\tau$ and $e=\tau-\omega$. The two interior selections and the spacings give
\[
         e\ge100z,\qquad G\ge8e,\qquad
         \tau-\lambda,\ \rho-\sigma\ge40G.
\]
Each peak, trough or nearby line differs from its centre by at most $2z$, since $2^{3b}d+2d\le g$. In the notation of \eqref{eq:variables},
\[
        |D-G|\le4z,\qquad |(t-a)-G|\le4z,\qquad |(t-W)-e|\le4z.
\]
More precisely, $|a-(\tau-G)|\le6z$ since $a=2t-T$. Thus a witness within $2z$ of $\omega$ belongs to $[a,t)$ for \emph{every} possible choice from the same five bins, even in another preimage.

For the inner guard inequalities, $L\le\tau-40G+2z$ while $a\ge\tau-G-6z$. Also $R\ge\sigma+40G-2z$ and $2D+s\le2G+\tau+12z$. These bounds imply $L<W$, $L\le a-2$, $R\ge2D+s+2$ and $R-2D-a>2d$. For the outer inequalities, the first interior selection placed the entire group at distance at least forty times its span from the two original extreme centres. Those centres lie within $z$ of $[0,h]$. Hence $t-L\le h-t$ and $R-U\le U-1$. This proves \eqref{eq:guards}. Different groups are separated by at least $100z$ before the shifts of at most $2z$, so their guard intervals are disjoint.

\step{Count marked inputs and outputs}
Apply the second fold in each group. Record $d$, the two ends of the dyadic parent interval in integer position units, the depth difference and the five bin indices in each group. There are at most
\[
             (b^2+1)(2^{2\ell+1}+1)^2(b+1)\,2^{5bp}
\]
records. Each input carries at least $(N2^{70b})^{2p}$ choices of marks. Given the output and the record, Lemma~\ref{lem:decode} gives at most $N^{2p}$ marked preimages. Since length is preserved and height does not increase, the total weight available to outputs is at most $H$ by \eqref{eq:height}. Dividing by the number of marks bounds the exceptional weight by
\[
 H(b^2+1)(2^{2\ell+1}+1)^2(b+1)\,2^{5bp-140bp}
                         \le 2^{-10b^3}.
\]
The exponent is cubic because we made $p=b^2$ second folds. This will allow even a crude inverse bound on exceptional outputs in Section~\ref{sub:restore}.
\end{proof}

\subsection{How to specify the intervals for the first folds}\label{sub:address}
We return to the original bridge. To undo $b$ folds we need to know where to look for each one. A list of $b$ positions, each somewhere between $0$ and $H$, could take order $b\log H$, or $b^3$, bits. That would use up more than we gain by folding. The intervals can be chosen to share enough of their dyadic ancestry that we can describe them all in order $b^2$ bits.

\begin{lem}\label{lem:address}
Let $S$ be a set of at least $N/2$ integers in $[1,h)$, with $h\le H$. There exist $b$ dyadic intervals of common width $R_0$, each at distance at least $3R_0$ from $0,h$, with gaps at least $R_0$ between them. Each contains at least $b^{100}$ cells of common width $r_0$ containing at least $Q_*$ points apiece, where $R_0/r_0\le2^\ell$. The $b$ intervals can be specified in at most $30b^2$ bits. The record need not specify the cells.
\end{lem}
\begin{proof}
Bisect $[0,2^{b^2})$. In Lemma~\ref{lem:tree} take $q=b^2$, $s=\ell$, $P=b^{200}$ and $K=Q_*$. Since
\[
   2Q_*(b^2+1)b^{200(\lceil b^2/\ell\rceil+1)}
                  \le N2^{(-300+o(1))b}<N/2 ,
\]
some subtree of depth $m_0\le\ell$ has at least $b^{200}$ heavy cells at its bottom level.

In this subtree call a node \emph{rich} if it contains at least $b^{100}$ of these bottom cells. Write $P_j$ for the number of rich nodes at relative depth $j$. Charging each heavy bottom cell to its last rich ancestor gives $2b^{100}\sum_j P_j\ge b^{200}$. Choose $j$ maximizing $2^{-j/b}P_j$. Then
\[
 P_j\ge\frac{b^{100}2^{-\ell/b}}{2(\ell+1)}\ge b^{85},\qquad
 \sum_{i=0}^j P_i\le P_j\sum_{q\ge0}2^{-q/b}\le2bP_j.
\]
The first inequality tells us that we have plenty of intervals to choose from. The second explains the choice of the weight $2^{-j/b}$. It keeps the number of ancestors small compared with the number of intervals at level $j$.

Let $R_0$ be the width at this level. Discard rich intervals within $3R_0$ of either endpoint $0,h$. There are only a bounded number of these, since every rich interval meets $S$. Keep every other remaining rich interval. Group them consecutively in batches of $b$ and drop an incomplete final batch. The number $g_0$ of batches is at least $P_j/(3b)$.

For each batch list its intervals and all their ancestors up to the subtree root. The combined size of the lists is at most $2bP_j+g_0(\ell+1)$. Indeed, every ancestor is rich. Its selected descendants form a consecutive run. Each extra listing of the ancestor crosses a batch boundary, and a boundary can be charged at most once per level. By averaging there is a batch using at most $8b^2$ nodes.

The address of the subtree root takes at most $b^2$ bits. Record its depth and the selected depth in $O(\log b)$ bits. The rest of the record describes a single tree. Starting at the root, write two bits to say which children are present, then visit the left subtree before the right, skipping absent children. The same rule lets us read the tree back, as Figure~\ref{fig:tree} illustrates. The total is less than $30b^2$ bits, even after padding to a fixed length.
\end{proof}

\pic{.89}{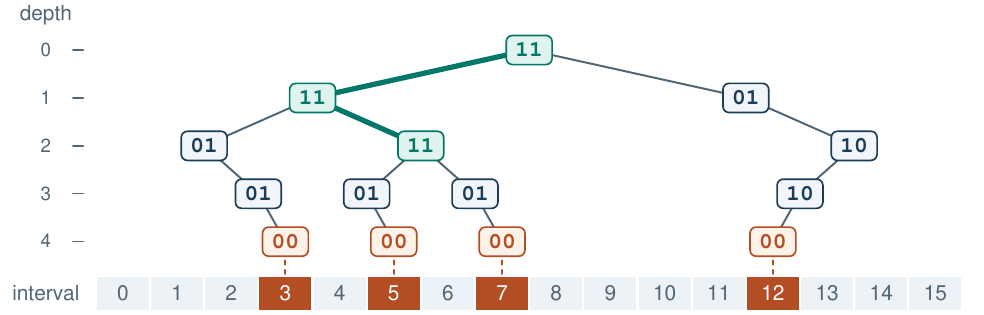}{fig:tree}{Intervals 5 and 7 share the two green edges. Each node records its children, left first. Thus \texttt{01} keeps only the right child and \texttt{00} ends a branch.}

\subsection{Choosing the two cuts inside an interval}\label{sub:produce}
Take $S$ to consist of at least $N/2$ fold points of one sign, and fix an interval $J$ from Lemma~\ref{lem:address}. We want at least $Q_*^2$ ways to fold inside $J$. Two of the small cells in $J$ will supply the cuts. We need a few more cells so that after folding we can still find the two lines required in Section~\ref{sub:exceptional}.

Keep every hundredth heavy bottom cell in $J$. Fix a fold point in each of the two extreme cells as guards $L,R$. Make an interior selection among the centres using those extremes. Since $R_0/r_0\le2^\ell$, at least $b^{90}$ centres remain in a subinterval of length at most one fortieth of its distance to either extreme centre.

Observe the dyadic tree from $J$ to the bottom every $b$ levels, including the last level even if the last step is shorter. Some node must have at least $2^{20}$ descendants at the next observation containing retained centres. Otherwise there would be at most $2^{20\lceil\ell/b\rceil}<b^{90}$ centres. Keep every hundredth such descendant in spatial order, choosing one of the retained centres from each. This gives at least $1000$ representatives. If the descendants have width $r'$, the minimum spacing $m_*$ and total span $L_*$ of the representatives satisfy
\begin{equation}\label{eq:spacing}
                    m_*\ge99r'\ge99r_0,\qquad L_*\le2^b r'.
\end{equation}

Divide their span into eight equal parts and choose one containing at least a hundred representatives. Within this part take a closest pair and the farther of the two extreme representatives from this pair. The closest gap is at most $1/99$ of the span within the part, and the farther gap is at least $49/99$ of that span. We can therefore label the three points in one of the following ways,
\[
 \begin{array}{ll}
 w_*<t_*<s_*, &8(t_*-w_*)\le s_*-t_*,\\
 t_*<s_*<w_*, &8(w_*-s_*)\le s_*-t_* .
 \end{array}
\]
Reserve also the more distant endpoint of the entire span $L_*$. Its distance from the chosen eighth is at least $7L_*/16$.

Choose freely one fold point in each bottom cell centred at $t_*,s_*$. Call their levels $t,s'$. In the cells of $w_*$ and the distant endpoint fix one fold point each. The new drop is $\delta_0=s'-t$, which is $D$ in the degenerate case of Lemma~\ref{lem:geom}. Choose the dyadic $d$ with $d\le\delta_0<2d$. Every level differs from its centre by at most $r_0/2$, so \eqref{eq:spacing} gives
\[
 98r'\le\delta_0\le L_*/8+r_0,\qquad
 R_0/d\le2^\ell,\qquad L_*/d\le2^b .
\]
The interior selection leaves both guards at distance at least $10\delta_0$ from the chosen levels and ensures $2\delta_0<R_0/4$. Since $J$ is at least $3R_0$ from either end of the bridge, \eqref{eq:guards} holds.

It remains to see what has become of our two reserved lines.
\begin{itemize}
\item If $w_*$ is on the left, the chosen line in its cell is a left witness. If it is on the right, subtract $2\delta_0$ from its index $w'$ to obtain a right witness. In the latter case the distances to trough and peak are $w'-s'$ and $\delta_0-(w'-s')$. The spacing and the factor eight above make both at least $m_*/2\ge2^{-3b}d$. The same calculation on the left uses $t-w'$ in place of $w'-s'$.
\item The line supplied by the distant endpoint was more than $2\delta_0$ away from both cuts. It stays a single-crossing line of the whole bridge, translated by $-2\delta_0$ if on the right. It lies between the new guards and within $2^{3b}d$ of the peak.
\end{itemize}
Every choice therefore meets the two line conditions for a candidate. The remaining requirement, a bound on all subbridges after straightening, is the reason to work with a minimal subbridge in the next step.

\subsection{Recovering the first folds and summing the weights}\label{sub:restore}
\begin{proof}[Proof of Theorem~\ref{th:tail}]
From a bridge with at least $N$ fold points choose an inclusion-minimal subbridge $B$ still having at least $N$. Every proper subbridge of $B$ has fewer than $N$ fold points. The two discarded strings, possibly empty, have total weight at most $H+1$ each by \eqref{eq:height}. We work first with $B$.

Choose the more frequent sign and apply Sections~\ref{sub:address} and~\ref{sub:produce}. Perform the $b$ first folds simultaneously. There are at least $Q_*^{2b}$ markings of each input. Only the $b$ intervals, encoded in at most $30b^2$ bits, accompany the output.

\step{Where to look for the descent}
Given the record, restore the folds from left to right. Suppose that the earlier intervals have already been restored and the current one is $J=[a_0,a_0+R_0)$. In the \emph{current} bridge, find the first and last single-crossing lines whose indices lie in $J$. Let $Z$ be the subbridge between their cuts. This choice depends only on what is visible at this stage of the inverse procedure.

To see why $Z$ contains exactly the part we need, observe first that both new guards $L,R-2\delta_0$ lie in $J$. They enclose the descent, its witness and its nearby single-crossing line. The next interval starts at least $2R_0$ to the right of $a_0$. Its left guard is now at least
\[
               a_0+2R_0-2\delta_0>a_0+R_0.
\]
Consequently no later fold changes $Z$. Restoring earlier folds merely translated this entire segment. Thus $Z$, up to translation, was also a subbridge of the \emph{initial output}. We can therefore decide at the outset whether the output has an exceptional subbridge. We never need to repeat this test as we undo the folds.

Straighten the intended descent in $Z$. Its left boundary cut stays fixed and the right one moves right by $2\delta_0$. They are cuts of $B$, since they were outside the reflected portion, at or beyond the guards. They bound a proper subbridge of $B$ because $J$ lies at least $3R_0$ from both ends. The two original fold points remain fold points there, and every subbridge of this proper subbridge has fewer than $N$ fold points. Moreover $Y(Z)/d\le R_0/d\le2^\ell$. Hence the descent we must undo really is a candidate in $Z$.

\step{1. Multiplicity on ordinary outputs}
If the initial output has no exceptional subbridge, none of the subbridges $Z$ just constructed is exceptional. There are at most $b^2+1$ dyadic scales and at most $M$ candidates per eligible scale. Once we choose a descent, its two times tell us where to straighten the path. The same two times then identify both original marks. Induction over the $b$ intervals gives at most
\[
                             [(b^2+1)M]^b
\]
marked preimages per record. The total weight of outputs in this class is at most $H$.

\begin{samepage}
\step{2. Weight of exceptional outputs}
If an output contains an exceptional subbridge, sum over such a subbridge and the two outer strings. Lemma~\ref{lem:rare} and \eqref{eq:height} bound this total weight by $(H+1)^2 2^{-10b^3}$. These outputs are so rare that we can afford to specify the integer peak and trough and the side of the witness at every step. With this information, Lemma~\ref{lem:loc} determines the descent uniquely. This gives at most $[2(H+1)^2]^b$ choices. Guessing times instead of levels would give no uniform bound when $m=\infty$.\par
\end{samepage}

\begin{samepage}
\step{3. The final double count}
We count the same marked folds in two ways. Each input $B$ contributes its weight at least $Q_*^{2b}$ times. For each output there are at most $2^{30b^2}$ interval records, and for each record we have just bounded the number of possible inputs. Restoring the strings on either side of $B$ contributes a further factor $(H+1)^2$. Since the folds preserve length, the total weight of bridges with $N(\beta)\ge N$ is at most
\begin{equation}\label{eq:book}
 \frac{(H+1)^2\,2^{30b^2}}{Q_*^{2b}}
 \left\{
 \underbrace{H[(b^2+1)M]^b}_{\text{ordinary outputs}}
 +
 \underbrace{(H+1)^2 2^{-10b^3}[2(H+1)^2]^b}_{\text{exceptional outputs}}
 \right\}.
\end{equation}

\end{samepage}
For the first contribution, including the common prefactor, use $\log_2(H+1)\le b^2$ and $M/Q_*^2=2^{-(A-1100)b}$. Its base-two logarithm is at most
\[
             \big(2+30+1-(A-1100)+o(1)\big)b^2.
\]
For the second contribution the coarse inverse costs at most $2b^3+O(b)$ bits. The exceptional weight supplies $-10b^3$ in the logarithm, leaving at most $-8b^3+O_A(b^2)$. Our choice of $A$ bounds the sum by $H^{-D_0}$ for large $H$.

Finally $N=2^{Ab}\le E_C(H)$ for a suitable $C$. Bounded heights are covered by increasing $C$, since $N(\beta)\le H$. For nonintegral $H$ use the same argument with $b=\lceil\sqrt{\log_2(4H)}\rceil$ and integer heights at most $\lfloor H\rfloor$. This proves \eqref{eq:tail}.
\end{proof}

We can now see where the square root comes from. Each of the $b$ folds saves order $b$ bits. Describing the intervals together takes order $\log H$ bits. The two quantities $b^2$ and $\log H$ balance precisely when $b$ is of order $\sqrt{\log H}$. The second fold lets us stop the description at the intervals, leaving the two cuts inside each one unspecified.

\section{Bridges, polygons and the two-step ratio}\label{sec:fixed}
\subsection{Hitting a prescribed length}
An upper bound on the weight of bridges at a given length follows at once from renewal. For a lower bound we face a small difficulty. A sequence of independent pieces may skip right over the length we want. By using $z_m$ we can limit how far it skips. We shall find one good length in $[m,2m]$ and then repeat the argument on the steps left to fill.

Take vertical bridges and fix $m\ge2$. Since $c_{m-1}x^{m-1}\ge1$, \eqref{eq:uniform} gives
\[
 (m-1)\log(z_m/x)\le\log(c_{m-1}z_m^{m-1})\le E_{C_1}(m).
\]
Sample independent pieces with law $Q_m$ and stop when their lengths first sum to at least $m$. The sum lies in $[m,2m]$. For some deterministic $j$ in this interval the probability of stopping at $j$ is at least $1/(m+1)$. By unique decomposition this probability is at most $b_j z_m^j$. Here $j$ can exceed $m$, since only the individual pieces have been truncated. Consequently
\[
              -\log(b_jx^j)\le\log(m+1)+\frac{2m}{m-1}E_{C_1}(m)\le E_C(m).
\]

To obtain length $n$ exactly, proceed as follows. Whenever $r\ge8$ steps remain, take $m=\lfloor r/4\rfloor$ and append any bridge of the chosen length $j$. Since $r/8\le j\le r/2$, after $O(\log n)$ choices fewer than eight steps remain. Fill them with vertical steps. The lengths are predetermined, so cutting at their partial sums recovers all the choices. Multiplying their weights gives $-\log(b_nx^n)\le E_{C'}(n)$. The opposite inequality follows from renewal in length.

\subsection{Closing two bridges}
We can make a polygon from two bridges with the same endpoint, even if their paths cross many times. The trick is to extend each bridge periodically before moving the two apart.

Group the $n$-step bridges by their endpoints. There are at most $(2n+1)n$ endpoints, so Cauchy--Schwarz gives at least $c b_n^2/n^2$ ordered pairs with a common endpoint $\zeta=(u,d)$. Extend each bridge periodically in both directions by translations through $\zeta$. Successive copies meet only at their join, by the strict lower boundary of a bridge.

On row $y$ let $r_1(y)$ be the rightmost abscissa of the first path and $l_2(y)$ the leftmost of the second. The difference is periodic with period $d$. Translate the second path horizontally by
\[
                     1+\max_y\big(r_1(y)-l_2(y)\big).
\]
The two paths now just miss each other. They are disjoint, but on a row attaining the maximum they have adjacent vertices $v,v+e_1$. Follow each path for one period from these vertices. Join the two arcs by the edge between their starting vertices and its translate through $\zeta$. This gives a simple polygon of perimeter $2n+2$.

Given its translation class, specify a starting vertex and direction so as to read off the two $n$-step arcs separated by the joining edges. Reverse the second arc. A cyclic shift of each step sequence recovers the original pair. There are at most $2(2n+2)n^2$ possibilities. Thus
\begin{equation}\label{eq:poly}
                         p_{2n+2}\ge c b_n^2/n^5 .
\end{equation}

For the upper bound we use the insertion inequality $c_{j+s}\ge c_jp_s$ for $j\ge0$ and even $s\ge4$. Put the leftmost column of a polygon just to the right of the rightmost column of a walk. The former contains a vertical edge, since at a leftmost vertex at most one neighbour lies to the right. If the latter also contains a vertical edge, align the edges and replace them by the two horizontal edges of the same unit square. The walk now makes a detour of $s$ extra steps.

Otherwise every vertex in the rightmost column of the walk is an endpoint. From one such endpoint take a horizontal step to the lower end of the chosen polygon edge, then traverse the polygon with this edge deleted. At the original start, read the added portion backwards before following the walk. Fix all choices deterministically and translate the result to start at the origin.

Exactly $s$ vertices of the output lie strictly to the right of the seam. This determines the seam uniquely, since the occupied columns are consecutive. The number of edges crossing it, two or one, specifies which operation to undo. In the second case the missing edge joins the two ends of the arc on the right. Thus insertion is injective. Iteration gives $c_{rs}\ge p_s^r$, whence $p_s\le\mu^s$ on taking $r$th roots and letting $r\to\infty$. Apply \eqref{eq:poly} with $n-1$ in place of $n$ to finish \eqref{eq:lower}.

\subsection{Two patterns differing by two steps}\label{sub:patterns}
We use Kesten's pattern theorem \cite{Kes,Tag} and the shell construction of Duminil-Copin, Glazman, Hammond and Manolescu \cite[Section 3]{Shell}. For the application to finite memory in Section~\ref{sec:window}, it will matter exactly which vertices a change of pattern adds.

Write $\mathrm N,\mathrm E,\mathrm S,\mathrm W$ for the four compass directions. The short pattern is
\[
 \mathrm A=\mathrm N^8\mathrm E^8\mathrm S^8\mathrm W^2
               (\mathrm N^7\mathrm W\mathrm S^7\mathrm W)^2
                \mathrm N^7\mathrm W\mathrm S^7 .
\]
The long pattern $\mathrm B$ replaces the step from $(6,3)$ to $(6,4)$ by $\mathrm E\mathrm N\mathrm W$. The patterns have lengths $73$ and $75$. Both go from $(0,0)$ to $(1,0)$ and visit every boundary vertex of $[0,8]^2$. The patterns visit every neighbour of either endpoint that lies inside the box. Thus the rest of any self-avoiding walk containing the pattern must stay outside the box. Lengthening inserts two interior vertices and preserves the order of all old vertices.

\pic{.79}{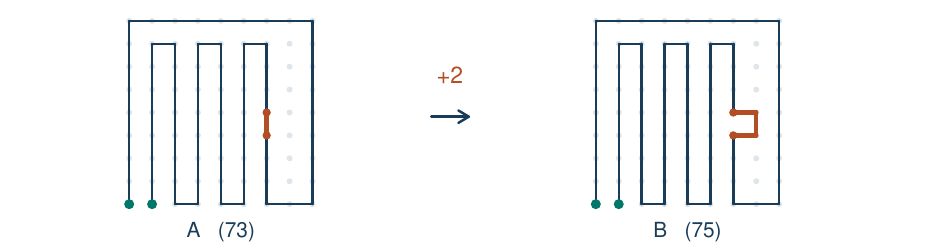}{fig:patterns}{The two patterns. The green vertices are the endpoints. The orange step on the left is replaced by three steps on the right. Both patterns occupy the entire boundary of the box.}

An occurrence is a translated copy in the walk. Two occurrences cannot overlap in a positive number of steps. A second start inside the first occurrence would require eight consecutive north steps. These occur only at the beginning, and the final step points south. Nor can either pattern contain the other. If the occurrences shared only the end of one and the start of the next, their boxes would be one horizontal unit apart and would share further boundary vertices. In fact any two intersecting translates of this square share a boundary vertex, so the boxes of distinct occurrences are disjoint.

Call each occurrence a \emph{slot}. Switching a slot preserves all other slots and creates no new ones, since any new occurrence would have to overlap the switched one. The class of walks obtained by filling the slots independently is called a \emph{shell}.

Both patterns are proper in the sense of the pattern theorem. One can repeat either at spacings $(12,0)$, walking from $(1,0)$ via $(1,-1),(11,-1),(11,0)$ to the next start. Thus, if $a,b$ count short and long slots, respectively, there exist $\kappa,c>0$ such that
\begin{equation}\label{eq:pattern}
              \Prob_n\{\min(a,b)<\kappa n\}\le Ce^{-cn}.
\end{equation}
Indeed, the exceptional counts have exponential growth rate strictly below $\mu$ by \cite[Definition 3 and Theorem 4]{Tag}, and $c_n\ge\mu^n$.

\subsection{Why a large change in the count must persist}
Put $z(n)=c_{n+2}/c_n$ and $W=a/(b+1)$. A shell present at length $n$ contributes $\binom{a+b}{b}$ walks there. At lengths $n+2$ and $n+4$ the lower index becomes $b+1$ and $b+2$, respectively. Dividing by the first binomial coefficient and summing over shells gives
\begin{align*}
 z(n)&=\E_n W+O(e^{-cn}),\\
 z(n)z(n+2)&=\E_n\frac{a(a-1)}{(b+1)(b+2)}+O(e^{-cn})
              =\E_n W^2+O(n^{-1}).
\end{align*}
A target shell missing at length $n$ has at most one long slot at the target length. Its contribution is covered by \eqref{eq:pattern} and $c_{n+2i}/c_n\le3^{2i}$ for $n\ge1$. For the last equality the difference of the two integrands is $a(a+b+1)/((b+1)^2(b+2))$. This is $O(1/n)$ when $b\ge\kappa n$, and at most $O(n^2)$ elsewhere.

Inserting a unit square gives $c_{n+4}\ge c_n$, so $1/9\le z(n)\le9$. Nonnegativity of the variance now gives $z(n)z(n+2)\ge z(n)^2-C/n$. Divide by $z(n)^2$ and take logarithms. Writing $\Delta f(n)=f(n+2)-f(n)$, we obtain for all large $n$
\[
                  \Delta f(n+2)-\Delta f(n)\ge-C/n .
\]
This inequality prevents the differences from falling too quickly. A large positive difference must persist to the right, and a large negative one to the left. To quantify this, let $t=|\Delta f(n)|$, which is bounded, and take $h=\lfloor\alpha nt\rfloor$ with $\alpha>0$ small enough that $2h\le n/2$ and $2Ch/n\le t/2$. In the positive case each of the $h$ differences starting at $n,n+2,\ldots$ is at least $t/2$. In the negative case those starting at $n,n-2,\ldots$ are at most $-t/2$. For $h\ge2$, telescoping and \eqref{eq:count} give
\[
                    c nt^2\le ht/2\le E_{C_1}(2n).
\]
For $h<2$ we already have $t=O(1/n)$. This proves \eqref{eq:ratio} and completes Theorem~\ref{main:count}.

\section{Descents in a piece and the speed of a bridge}\label{sec:slow}
Picture a tall bridge confined to a narrow vertical strip. If we exchange north with east and south with west along part of the bridge, we can turn some of its height into horizontal displacement. The danger is that the altered path may run into itself. Two diagonal lines, each crossed just once, would let us make the exchange safely.

What could prevent us from finding these lines? An irreducible bridge in the diagonal direction must come back across every interior line. We show that a few disjoint descents usually suffice to account for all these crossings.

\subsection{Covering a piece by descents}
Work in either coordinate system. Consider a piece of height $h$. For each $1\le a<h$ there is a crossing of line $a$ to the left. Among pairs of times with $i<j$ and $X_i>a\ge X_j$, maximize $X_i-X_j$, breaking ties in favour of the larger $X_i$. Keep only the distinct pairs of levels $(P,B)=(X_i,X_j)$. For each such pair, take $j$ to be the last visit to $B$ and $i$ the last visit to $P$ before $j$. Call these \emph{record pairs}. There are none if $h=1$.

Each pair satisfies \eqref{eq:drop}. Indeed, no level above $P$ is reached by the last visit to $B$, and no level below $B$ is reached after the first visit to $P$. Either would improve the maximizing pair for the line in question. In particular $P$ determines $B$. If $P<P'$, the first visit to $P'$ must follow the last visit to $B$, since otherwise $(P',B)$ would be better than $(P,B)$. Thus $B'>B$ and the time intervals of the records are disjoint. Every interior line is covered, so
\begin{equation}\label{eq:cover}
                          \sum_{(P,B)}(P-B)\ge h-1 .
\end{equation}
Choose any subset of the records and cut at both ends of each chosen descent. The resulting segments are alternately rightward and leftward bridges. For an ascent the strict lower bound follows from the last visit to the preceding trough, and the upper bound from the prefix maximum at the next peak. This argument does not require the records to be consecutive.

\begin{lem}[Number of records]\label{lem:record}
For each $B_0>0$ there is $K$ with the following property for all large $N$. Among walks of length at most $2N$, those containing an irreducible axial or diagonal bridge segment with more than $E_K(N)$ record pairs have total critical weight at most $\exp[-E_{B_0}(N)]$.
\end{lem}
\begin{proof}
Let $M_d$ count the records in a piece with $d\le P-B<2d$, for dyadic $d$. Choose $p\ge1$ of them and cut at their ends. Each of the $2p+1$ bridges has height at least $d$, and every single-crossing line in it is within $2d+1$ levels of an end.

The assertion about single crossings is immediate for a descent, whose entire span is below $2d$. Consider an ascent from $B$ to $P'$. For $P\le a<B'$, a single crossing of line $a$ on this ascent would be a single crossing in the whole piece. Indeed, the earlier path stays at or below $P$, the later path at or above $B'$. This is impossible for an interior line. For the first and last ascents use $P=B=0$ and $P'=B'=h$, respectively, allowing the root line.

In each segment mark one piece, with weight $p_d$ as in \eqref{eq:U}, requiring that the strings on either side each have height at most $8d$. The sum of the allowed marking weights is at least one. Up to height $8d$ all pieces are eligible and their heights sum to at least $d$. Above that height, a single piece spans the region free of single-crossing lines. Its height is at least $8d-2(2d+1)\ge d$ and both remaining strings are short enough.

We have arrived at the same counting problem as in Section~\ref{sec:red}. With $Q$ in \eqref{eq:U}, each mark contributes $U_d^{-1}$, each outer string at most $C U_d$, and each of the $2p$ junctions at most $U_d E_C(d)$ by \eqref{eq:joint}. The ordered segments recover the walk and the chosen records. Hence
\[
 \E_Q\binom{M_d}{p}\le (CU_d)^2 U_d^{-(2p+1)}
                         \big(U_d E_C(d)\big)^{2p}
                   \le C U_d\big(E_{C'}(d)\big)^p .
\]
Multiply by $(2E_{C'}(d))^{-p}$ and sum from $p=0$. The binomial theorem and $U_d\le d$ give
\[
                  Q\{M_d\ge t\}\le Cd\exp[-ct/E_{C'}(d)] .
\]
There are at most $1+\log_2(2N)$ relevant scales. If the total exceeds $E_K(N)$, one scale carries at least the average. Sum over scales and directions, and allow arbitrary walks before and after the piece. Each costs at most $(2N+1)\exp(E_{C_1}(2N))$ by \eqref{eq:uniform}. Taking $K$ sufficiently large absorbs both costs.
\end{proof}

\subsection{A comparison principle for speed}
For a vertical piece write $L,Y,X_1$ for its length, height and horizontal displacement. Put
\[
 A(t)=\E_Q(L\wedge t),\qquad B(t)=\E_Q[Y\ind_{\{L\le t\}}],\qquad
 r(t)=B(t)/A(t).
\]
One can think of $r(t)$ as the speed we see if we stop reading a piece after $t$ steps and count its height only if we have seen it through to the end. A longer piece contributes $t$ steps but no height. Our aim is to show that
\begin{equation}\label{eq:rate}
          r(t)\le e^{-cF(t)},\qquad A(t)\ge x e^{cF(t)}
                       \qquad(t\ \text{large}).
\end{equation}
The second inequality follows from the first since the one-step piece contributes $x$ to $B(t)$. In this section we work with integer arguments. The bound for $r$ extends to real arguments by rounding down and reducing $c$.

Fix $B_0>C_1+10$, choose $K$ sufficiently large and put $Z=E_K(N)$ and $\eta=10^{-12}$. Let $v$ be a positive nonincreasing function on the integers from $1$ to $N$ satisfying
\begin{equation}\label{eq:v}
 \begin{aligned}
 v(l)&\ge r(l),\qquad v(l)\ge Z^{-1/2},\qquad v(l)\ge2\quad(l\le\sqrt N),\\
 v(m)&\le(1+\eta)v(l)\qquad\big(l/(2Z^{10})\le m\le l\big).
 \end{aligned}
\end{equation}
The point of the next lemma is the gap between the constants $2$ and $0.70$. A piece must return across every interior line. A bridge made up of many short pieces need only return across lines interior to those pieces.

\begin{lem}[Speed comparison]\label{lem:speed}
For all large $N$, outside a set of total critical weight at most $\exp[-E_{B_0}(N)]$ among walks of length at most $2N$, the following hold simultaneously. Every axial bridge segment of length $l\le N$ has height at most $2lv(l)$, and at most $0.70lv(l)$ if it is irreducible. Every axial or diagonal irreducible bridge segment has at most $Z$ record pairs.
\end{lem}
\begin{proof}
Apply Lemma~\ref{lem:record} with $B_0+2$. We need one further probabilistic estimate before starting the induction.

\step{Concentration for short pieces}
For $\sqrt N<l\le N$ set $s=s_l=\lfloor l/Z^6\rfloor$. Among axial bridges of length $l$, the total critical weight violating
\begin{equation}\label{eq:short}
                    \sum_{i:L_i\le s}Y_i\le1.2\,l\,v(l)
\end{equation}
is at most $2l e^{-c Z^5}$. To see this, fix the number $k\le l$ of pieces and use independent samples from $Q$. With $k$ fixed their product probability is exactly the critical weight. We keep the pieces independent by asking for less than the full event. Depending on $k$, we use either the restriction on length or the excess of height.

If $k>1.05l/A(s)$, it is already unlikely that all the pieces fit into $l$ steps. Using $e^{-\theta u}\le1-(1-e^{-\theta})u$ for $0\le u\le1$ with $u=(L\wedge s)/s$, we have
\[
 \Prob\Big\{\sum_{i=1}^k L_i\le l\Big\}
 \le\exp\!\left(\frac{\theta l-(1-e^{-\theta})kA(s)}s\right)
 \le e^{-cl/s}
\]
for sufficiently small fixed $\theta>0$. If $k\le1.05l/A(s)$, we turn instead to the short pieces. Their expected total height is at most
\[
                   kB(s)\le1.05l r(s)\le1.06l v(l)
\]
by \eqref{eq:v}. Apply $e^{\theta u}\le1+(e^\theta-1)u$ to $u=Y\ind_{\{L\le s\}}/s$. The probability of exceeding the bound in \eqref{eq:short} is at most
\[
      \exp\!\left(\frac{(e^\theta-1)1.06lv(l)-1.2\theta lv(l)}s\right)
           \le e^{-clv(l)/s}.
\]
Since $l/s\ge Z^6$ and $v(l)\ge Z^{-1/2}$, summing over $k$ proves the claim. Allow arbitrary walks on both sides as in Lemma~\ref{lem:record} and sum over $l$ and orientations. For large enough $K$ the two exceptional sets together have the stated weight.

\step{What remains to be proved by induction}
Fix a walk outside these sets. We prove both height bounds together, in order of increasing $l$. For $l\le\sqrt N$ the trivial bound $l$ suffices. Assume both assertions at all smaller lengths. There is a reason to start with a single piece at length $l$. Cutting it at the records gives shorter bridges, for which the weaker bound is already available. Once we have proved the stronger bound for that piece, we can use it in any bridge of length $l$.

\step{An irreducible bridge}
Let its height be $h$. For $h=1$ the bound follows from $lv(l)\ge l/\sqrt Z$. Otherwise cut at all records. There are at most $2Z+1$ segments, each strictly shorter than $l$. The sum of their spans equals the net height plus twice the total drop, hence is at least $3h-2$ by \eqref{eq:cover}. Bound segments shorter than $l/Z^3$ by their lengths. For each remaining segment of length $m$, induction bounds its span by $2mv(m)\le2(1+\eta)mv(l)$. Thus
\[
         3h-2\le(2Z+1)l/Z^3+2(1+\eta)lv(l).
\]
After division by $lv(l)$ the first term on the right and the constant $2$ are uniformly negligible. Since $2(1+\eta)/3<0.70$, this proves the stronger bound.

\step{A general bridge}
Decompose it into pieces. Those of length at most $s_l$ contribute at most $1.2lv(l)$ by \eqref{eq:short}. A longer piece of length $m$ contributes at most $0.70mv(m)$, by induction if $m<l$ and by the preceding paragraph if $m=l$. In either case $v(m)\le(1+\eta)v(l)$. The sum is bounded by
\[
                     \big(1.2+0.70(1+\eta)\big)lv(l)<2lv(l).
\]
This closes the induction.
\end{proof}

On any walk satisfying the lemma, the span of either axial coordinate on a segment of length $q\le N$ is at most
\begin{equation}\label{eq:span}
                              2qv(s)+s\qquad(1\le s\le N).
\end{equation}
Indeed, of the two extreme levels take the one reached first. From its last visit before the first hit of the other extreme to that hit we have an axial bridge, suitably oriented. If its length is at least $s$, apply the lemma and monotonicity. Otherwise its span is less than $s$.

\subsection{Why short pieces must carry nearly all the height}
Suppose the truncated speed decays more slowly than we claim. We shall look at a length where it is unusually large compared with its values at all shorter lengths. The gain for a single piece in Lemma~\ref{lem:speed} then leaves little room for long pieces to contribute.

Choose $\epsilon>0$ so small that $50K\epsilon<\log(1+\eta)$ and $\epsilon<K/2$. Suppose that $r(t)e^{\epsilon F(t)}$ is unbounded. Take integers $N\to\infty$ at which it sets new records, and put
\[
            \rho=r(N),\qquad H=N\rho,\qquad
            v(l)=\rho(N/l)^{4\epsilon/F(N)} .
\]
For these $N$, $\rho\ge e^{-\epsilon F(N)}\ge Z^{-1/2}$. The record property gives $r(l)\le\rho\exp(\epsilon(F(N)-F(l)))$, so $v(l)\ge r(l)$ by
\[
              F(N)-F(l)=\frac{\log(N/l)}{F(N)+F(l)} .
\]
For $l\le\sqrt N$ we have $\log v(l)\ge-\epsilon F(N)+2\epsilon\log N/F(N)\to\infty$. Finally $(2Z^{10})^{4\epsilon/F(N)}\le1+\eta$. Thus \eqref{eq:v} holds.

Choose a dyadic $s$ in $[N/Z^8,N/Z^6]$ with $sQ(L>s)\le\eta A(N)$. The number of dyadic scales in this interval tends to infinity, whereas pointwise $\sum_s s\ind_{\{L>s\}}\le2(L\wedge N)$ over this range. Splitting $L=(L-s)+s$ gives
\begin{equation}\label{eq:mid}
              \E_Q[L\ind_{\{s<L\le N\}}]\le A(N)-A(s)+\eta A(N).
\end{equation}
For $s<L\le N$, Lemma~\ref{lem:speed} bounds the height of a piece by $0.70Lv(L)\le0.71\rho L$ off an exceptional set. Count each exceptional piece as a walk in its own right. Its contribution, summed over the set, is at most $N\exp[-E_{B_0}(N)]=o(\rho A(N))$. Short pieces satisfy $B(s)\le(1+\eta)\rho A(s)$. Adding the two bounds gives
\[
 \rho A(N)\le(1+\eta)\rho A(s)
 +0.71\rho\big(A(N)-A(s)+\eta A(N)\big)+o(\rho A(N)).
\]
Hence $0.29(A(N)-A(s))\le(1.71\eta+o(1))A(N)$. Substituting back into \eqref{eq:mid} and the bound on $B(N)-B(s)$, and using $(N-s)Q(L>N)\le A(N)-A(s)$, we obtain
\begin{equation}\label{eq:dom}
 \begin{aligned}
 A(s)&\ge(1-10\eta)A(N), & B(s)&\ge(1-10\eta)\rho A(N),\\
 \E_Q[L\ind_{\{s<L\le N\}}]&\le11\eta A(N),&
 NQ(L>N)&\le20\eta A(N).
 \end{aligned}
\end{equation}
Thus the same short pieces account for almost all the truncated length and almost all the height. Their heights add, while their horizontal displacements have mean zero. The next section shows why this gives us too many narrow bridges.

\section{Exchanging the coordinates between two diagonal cuts}\label{sec:swap}
\subsection{A surplus of narrow bridges}
Continue along the record sequence from the preceding section. Put $k_0=N/A(N)$. Since $A(N)\le2s$ by \eqref{eq:dom}, we have $k_0\to\infty$. We compare two families of vertical bridges of length at most $2N$. Those in the first climb to height close to $H$ while staying in a thin vertical strip. Those in the second end at horizontal distance at least $H/5$ from the origin. We will show that the first family has more weight, and then send it injectively into the second without changing the length of any bridge.

\step{Fluctuations of short pieces}
Sample $k\le8k_0$ independent pieces. For all large $N$, uniformly in $k$, the event below has probability at least $1-10^{-5}$.
\begin{equation}\label{eq:three}
\begin{aligned}
 &\max_{i\le k}L_i\le N,\qquad \sum_{s<L_i\le N}L_i\le10^{-4}N,\\
 &\max_{j\le k}\left|\sum_{i\le j}X_{1,i}\ind_{\{L_i\le s\}}\right|\le H/Z^2,\\
 &\left|\sum_{L_i\le s}Y_i-kB(s)\right|\le10^{-3}H,\qquad
 \sum_{L_i\le s}L_i\le kA(s)+10^{-3}N .
\end{aligned}
\end{equation}
By \eqref{eq:dom} and Markov's inequality the first line fails with probability at most $160\eta+88\cdot10^4\eta$. By left-right symmetry the horizontal displacements of the short pieces have mean zero. Their variances sum to at most $ksA(s)\le8sN$. By Kolmogorov's maximal inequality the second line fails with probability at most $8Z^4sN/H^2\le8/Z$, since $\rho\ge Z^{-1/2}$. The same variance bound applies to the truncated heights and lengths. Chebyshev's inequality bounds the failure probability in the third line by $O(sN/H^2)=o(1)$.

\step{Controlling several descents at once}
Consider a bridge satisfying \eqref{eq:three} and Lemma~\ref{lem:speed}, with total length at most $2N$. Put $U=y+x_1$. For any $m\le Z+1$ time intervals with disjoint interiors, let $\Delta_\nu$ denote the increment over interval $\nu$. We claim
\begin{equation}\label{eq:down}
 \max_j|x_1(\omega_j)|\le H/100,\qquad
              \sum_{\nu=1}^m(-\Delta_\nu U)_+\le H/100 ,
\end{equation}
where $q_+=\max(q,0)$.

In each interval the complete short pieces contribute a difference of two partial sums in \eqref{eq:three}, hence at most $2H/Z^2$ in absolute horizontal displacement. Their vertical displacement is nonnegative. A fragment of a short piece at an endpoint costs at most $s$ in each coordinate.

For a complete long piece we cannot afford the additive $s$ in \eqref{eq:span} each time, since there may be as many as $10^{-4}N/s$ such pieces. Instead take the bridge realizing its horizontal span. If that bridge has length at least $s/Z^2\ge N/Z^{10}$, its height is at most $2(1+\eta)\rho L_i$ by Lemma~\ref{lem:speed} and \eqref{eq:v}. Otherwise the span is below $s/Z^2\le\rho L_i$. Again the vertical displacement of a complete piece is nonnegative.

For a fragment of a long piece of length $q$ use \eqref{eq:span}, giving at most $3\rho q+s$ in either coordinate. At most two fragments occur per interval, and the total length used from long pieces is at most $10^{-4}N$. We conclude that
\[
 \sum_{\nu=1}^m\big(|\Delta_\nu x_1|+(-\Delta_\nu y)_+\big)
        \le 2mH/Z^2+4ms+6\cdot10^{-4}H\le H/100 .
\]
Taking a single prefix proves the first part of \eqref{eq:down}. The second follows from $(-\Delta U)_+\le|\Delta x_1|+(-\Delta y)_+$.

\step{The weight of each family}
For fixed $k$ the probability of a bridge is its critical weight. Bridges with different piece counts are distinct. For $k_0\le k\le1.01k_0$, \eqref{eq:three} implies total length at most $2N$. Exclude the exceptional walks of Lemma~\ref{lem:speed}. The remaining bridges satisfy \eqref{eq:down} and
\[
                         0.99H\le y_{\rm end}\le1.03H .
\]
Indeed, the lower bound follows from $kB(s)-10^{-3}H$ and \eqref{eq:dom}. The upper bound follows from $1.01k_0B(N)+10^{-3}H+0.71\cdot10^{-4}H$, using the speed bound on each long piece. Summing over these $k$ gives an input family of critical weight at least $0.009k_0$.

In contrast, \emph{all} vertical bridges of length at most $2N$ with $|x_{1,\rm end}|\ge H/5$ have weight at most $0.001k_0$. For $k\le8k_0$, \eqref{eq:down} bounds their weight by $8\cdot10^{-5}k_0$ plus the exceptional weight. For $k>8k_0$, the exponential bound used in Section~\ref{sec:slow} gives
\[
 \Prob\Big\{\sum_{i=1}^k L_i\le2N\Big\}
 \le\exp\!\big((2N-(1-e^{-1})kA(s))/s\big).
\]
By \eqref{eq:dom} the first term of this geometric sum is at most $e^{-cN/s}$. Its sum is at most $C s e^{-cN/s}/A(s)=o(k_0)$. Summing over every possible output piece count is essential. The map below preserves length but can change the irreducible decomposition.

\subsection{Two diagonal cuts}
In each input bridge consider the two windows of $U$-levels
\[
               [0.28H,0.36H],\qquad [0.64H,0.72H].
\]
Each contains the index of a line crossed just once by the entire walk. To prove this, take the last minimum and the first maximum of $U$. Up to the last minimum, $U\le0.01H$ by \eqref{eq:down} applied to the interval ending at that minimum. From the first maximum onwards $U\ge0.97H$, since $U_{\rm end}\ge0.98H$. Thus the extrema occur in the stated order and enclose a diagonal bridge. Thus any line in either window crossed just once by this bridge is also crossed just once by the whole walk.

If some window contained no such line, one irreducible diagonal piece would span at least $0.08H-2$ levels. Its at most $Z$ records would account for a total drop of at least $0.08H-3$ by \eqref{eq:cover}, contradicting \eqref{eq:down}. This is why a bound on the largest individual drop would not suffice.

Choose the smallest single-crossing index in each window, say $a,b$, and let $i,j$ be the times just before the respective crossings. Interchange the horizontal and vertical increments of every step from $i$ to $j$, translating the suffix accordingly. The entire sequence of $U$-levels is unchanged. The prefix lies in $U\le a$, the middle after its first vertex in $a<U\le b$, and the suffix after its first vertex in $U>b$. Each part is simple and the three ranges are disjoint. In particular the sequence of $U$-levels still tells us exactly where we made the exchange. Repeating it recovers the original walk.

\pic{.92}{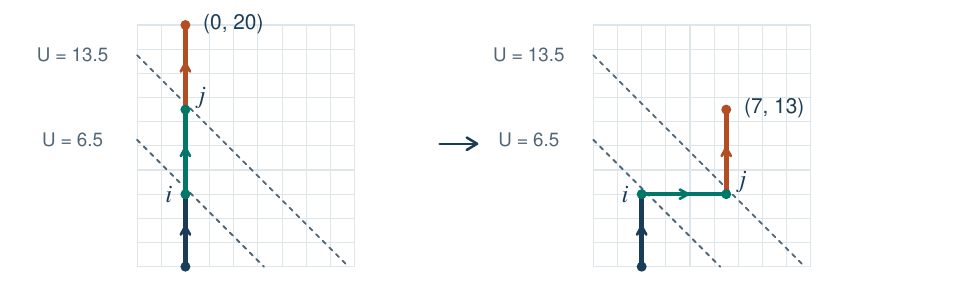}{fig:diag}{A reflection preserving $U=y+x_1$. Seven vertical steps between levels $6$ and $13$ become horizontal. The endpoint moves from $(0,20)$ to $(7,13)$. For a general bridge one must still check that the endpoint remains on the highest row.}

Write $x_t=x_1(\omega_t)$. At time $t$ in the new middle segment the height is $a-x_i+(x_t-x_i)$, in $[0.25H,0.39H]$. The unchanged prefix reaches at most $0.37H$. The vertical translation of the suffix is $-(b-a)+2(x_j-x_i)$, so its final height is at least
\[
                   0.99H-0.44H-0.04H=0.51H .
\]
The endpoint is still highest on the suffix. The original suffix lay above or on $y=b-0.01H$, so its new heights are at least $a-0.05H>0$. The output is therefore a vertical bridge. Its final horizontal coordinate is at least
\[
                       -0.01H+(b-a)-0.04H\ge0.23H .
\]
We have sent bridges of total weight at least $0.009k_0$ into a family of weight at most $0.001k_0$, preserving the weight of each bridge. This contradiction bounds $r(t)e^{\epsilon F(t)}$, proving \eqref{eq:rate} after decreasing the exponent constant.

\subsection{From critical weight to the uniform law}
For all large $N$ set $v(l)=e^{-cF(N)}(N/l)^{4c/F(N)}$ with $c>0$ sufficiently small. The verification of \eqref{eq:v} at record scales now works for every $N$. Use \eqref{eq:rate} for $l>\sqrt N$ and $v(l)\ge2$ below that range. Each coordinate span is attained on an axial bridge, and $lv(l)$ increases with $l$. By Lemma~\ref{lem:speed} the critical weight at length $N$ of walks of diameter greater than $2N e^{-cF(N)}$ is at most $\exp[-E_{B_0}(N)]$.

To amplify this estimate, fix $0<\alpha<1-\gamma$ and put $m=\lfloor n^\alpha\rfloor$, $q=\lfloor n/m\rfloor$ and $u=2e^{-cF(m)}$. Split the walk into $q$ blocks of length $m$ and a shorter remainder. If fewer than $uq$ blocks have diameter greater than $mu$, the triangle inequality gives total diameter at most $2nu+m<3nu$. Otherwise sum over the possible sets of large blocks, ignoring avoidance between blocks. The critical weight of walks of diameter greater than $3nu$ is at most
\[
         2^q\exp\!\left((q+1)E_{C_1}(m)-uq E_{B_0}(m)\right)
                 \le e^{-q},
\]
since $u E_{B_0}(m)/E_{C_1}(m)\to\infty$. This bounds the probability as well, since $c_nx^n\ge1$. Now $q\ge n^\gamma$ eventually and $F(m)/\sqrt{\log n}\to\sqrt\alpha$, proving \eqref{eq:speed}.

For sufficiently small fixed $v>0$, take $m=\lceil\exp(C\log^2(1/v))\rceil$ with $C$ large enough that $u\le v/4$. Keep $m$ fixed and let $n\to\infty$. The same bound gives a logarithmic rate at most $-1/m$. Increasing $C$ proves the second assertion of Theorem~\ref{main:speed}.

\section{A uniform count for walks with finite memory}\label{sec:mem}
A walk with memory $k$ can cross its own trail many times. Yet if we look at any $k$ consecutive steps, we see an ordinary self-avoiding walk. This suggests a way to use the fold-point estimate again. We first cut off two ends so that the middle can be counted at its exponential growth rate $\lambda_k$. At either end we then arrange for each pair of branches we unfold together to fit inside a single memory window.

Call a step sequence \emph{legal} if its vertices satisfy $W_i\ne W_j$ whenever $0<j-i\le k$. It suffices to consider even $k$, since the condition is unchanged on replacing an odd $k$ by $k-1$. For $n\le k$, \eqref{eq:memory} follows from $w_k(n)=c_n$ and $\lambda_k\ge\mu$. We seek a bound independent of $n$ for $n>k$.

\subsection{Cutting off the ends}
Read a legal word from the left. Call $i$ a \emph{support time} if at least $k$ steps remain and the next $k$ steps lie in one of the two closed horizontal half-planes through $W_i$. Cut at the first such time, taking the whole word if none exists. Call the portion cut off a cap. Every prefix $[0,s]$ of a cap satisfies
\begin{equation}\label{eq:cap}
 \text{All visits to its highest and lowest levels occur strictly after time }s-k.
\end{equation}
Indeed, any earlier visit would give a support time before the cut. Let $\mathcal H_k$ consist of all legal words satisfying \eqref{eq:cap} for every prefix, including the empty word. This necessary condition on caps suffices for an upper bound.

\begin{lem}[Weight of the ends]\label{lem:cap}
There is an absolute constant $C$ such that for every $t\ge0$,
\[
           \log\sum_{w\in\mathcal H_k} x^{|w|}e^{t|w|/k}
                   \le e^{2t} E_C(k).
\]
\end{lem}
\begin{proof}
Split at the first minimum. The suffix has length less than $k$ by \eqref{eq:cap}, so it is self-avoiding. Read the prefix backwards. It lies strictly above its starting level after the first vertex and splits at successive last extrema into branches of strictly decreasing spans. At every stage the remainder is the reverse of a prefix of the original word. By \eqref{eq:cap} even the last visit to its next extremum is fewer than $k$ steps away. Thus each branch is a self-avoiding bridge after reflection if necessary. Two strings on opposite sides of a junction avoid each other away from the join whenever their combined length is at most $k$.

\step{Keeping a junction inside the memory window}
Group branches by spans in $[d,2d)$ as before. To leave strings of length at most $k/2$ at both ends of each branch, we allow either one or two marks. Use the weights
\[
           p(\xi)=\min(1,Y(\xi)/d+L(\xi)/k),\qquad U=(\E_Q p)^{-1}\le d .
\]
All strings of height at most $4d$ and length at most $k$ together have critical weight at most $C U$. This follows as in \eqref{eq:sumU} with discount $e^{-Y/d-L/k}$ and prefactor $e^5$.

Give a single mark weight $p_i$ and a pair of marks $i<j$ weight $p_i p_j$. Keep only markings for which both outer strings have length at most $k/2$. Their weights sum to at least $1/16$. For a branch of length $l\le k/2$ all single marks are allowed and already contribute at least one. Otherwise regard the pieces as intervals in $[0,l]$. Let $u_i,v_i$ be the lengths of their intersections with $[0,k/4]$ and $[l-k/4,l]$, respectively, divided by $k$. Then
\[
                       \sum_{i,j}u_i v_j=1/16 .
\]
Every nonzero term has $i\le j$ and leaves at most $k/4$ steps at either end. For $i<j$ it is bounded by $p_i p_j$ and for $i=j$ by $p_i$. These terms correspond to distinct markings.

\step{Summing the weights}
Allow unrestricted marked pieces. Between two marks retain a string of height at most $2d$ and length at most $k$. The contribution from a branch between and including its marks is at most $U^{-1}+CU\cdot U^{-2}$. At an interior junction each adjacent string has height at most $2d$ and length at most $k/2$. When both are nonempty they unfold to a self-avoiding bridge of height at most $4d$ and length at most $k$, with a marked fold point. Below the fold threshold use the string estimate just proved, multiplied by the threshold. Above it apply \eqref{eq:tail} at $m=\infty$ and use at most $4d$ possible marks. Together with the empty cases this gives at most $U E_C(d)$ per junction.

The product structure is now exactly that of Figure~\ref{fig:seams}. A branch costs an additional factor $16$ for the lower bound on the marking weight, and at most $e^t$ for the exponential tilt since $l<k$. Thus \eqref{eq:sort} applies with $T=16C e^t E_C(d)$. Its logarithm is at most $e^{2t}E_{C'}(d)$. Sum over dyadic $d\le k$ and include the suffix, of weight at most $e^t\sum_{j<k}c_jx^j$. The result follows from \eqref{eq:count}.
\end{proof}

\subsection{The middle of the walk}
Cut from each end at the first support time. If the two caps meet or overlap in time, truncate one so that they share just a vertex. Membership in $\mathcal H_k$ is preserved by taking prefixes. If the intervening word has length $j<k$, there are at most $c_j$ possibilities. For $j\ge k$ the middle word has a supporting horizontal line at each end for the first $k$ steps read inwards. Write $N_j$ for the number of such legal words.

Concatenate $m$ of these words of length $j$. After each but the last, take a vertical step away from the half-plane containing its last $k$ steps. Reflect the next word vertically if necessary, so that its first $k$ steps lie on or beyond the new horizontal line, away from the preceding word. Resolve ties deterministically. A window of $k$ steps sees at most one added edge. If it sees one, its two parts lie in disjoint half-planes. The concatenation is legal. Cutting at known lengths recovers each word up to one reflection bit. Hence
\[
       N_j^m\le2^m w_k(mj+m-1),\qquad N_j\le2\lambda_k^{j+1},
\]
where the second inequality follows by taking $m$th roots and passing to the limit.

Here it matters that once we know the lengths of the two caps, there is only one possible length $j$ left for the middle. An extra sum over $j$ would have cost us the uniformity in $n$. Using $\lambda_k^{-1}\le x$ yields
\[
 w_k(n)\lambda_k^{-n}\le
 \left(\sum_{w\in\mathcal H_k}x^{|w|}\right)^2
 \max\{2\lambda_k,\max_{0\le j<k}c_j x^j\}.
\]
Lemma~\ref{lem:cap} at $t=0$ and Theorem~\ref{main:count} prove the upper bound in \eqref{eq:memory}. The lower bound is submultiplicativity. For later use, taking $t=\frac14\log R$ gives, for $R\ge E_{C'}(k)$ and $C'$ sufficiently large,
\begin{equation}\label{eq:captail}
         \sum_{w\in\mathcal H_k:\,|w|\ge kR}x^{|w|}
         \le\exp\big(R^{1/2} E_C(k)-\tfrac14 R\log R\big)
         \le e^{-c R\log R}.
\end{equation}

\section{Returns just beyond the memory window}\label{sec:window}
Which walks do we lose when we increase the memory by $2h$? Precisely those that revisit a vertex after more than $k$ but at most $k+2h$ steps. Such returns can come in clusters. We shall first bound the number of starting times of these returns in a window of $k$ steps, then the probability of seeing even one. The latter is what we need to compare growth rates.

\subsection{A stationary law and its local weight ratios}
To look at a typical part of a long walk without favouring either end, consider a finite legal word $w$ with a marked time $i$, where $0\le i\le |w|$. For $0<z<\lambda_k^{-1}$ give $(w,i)$ probability
\[
              \frac{z^{|w|}}{D(z)},\qquad
 D(z)=\sum_{n\ge0}(n+1)w_k(n)z^n .
\]
Move the mark to time zero. As $z\uparrow\lambda_k^{-1}$ the length tends to infinity in probability, since $D(z)\ge(1-z\lambda_k)^{-2}$. Given the length, the mark is uniform. Its distance from either endpoint therefore tends to infinity in probability. Compactness on the finite step alphabet gives a subsequential local limit on two-sided step sequences. Denote its law by $\Prob^{(k)}$. Moving the mark by one loses mass only at the endpoints, so this law is stationary. Write $W_i$ for the vertices with $W_0=0$. Only differences of positions will matter.

We shall use just two facts about this law. First, the unnormalized weight of a specified word $u$ of length $l$ immediately after the mark is at most $z^l(\sum_n w_k(n)z^n)^2$, by dropping the constraints on its two extensions. Divide by $D(z)$, use \eqref{eq:memory} and pass to the limit to obtain
\begin{equation}\label{eq:cyl}
                 \Prob^{(k)}(u)\le\exp(E_C(k))\,\lambda_k^{-l}.
\end{equation}
Second, suppose two legal words $u_1,u_2$ of lengths $l_1\ge l_2\ge2k$ have identical first $k$ steps and identical last $k$ steps. They permit exactly the same pairs of external extensions. Indeed, a window crossing either end sees only the common steps there. Marking the left end, the finite weights differ by the factor $z^{l_1-l_2}$. In the limit,
\begin{equation}\label{eq:localweights}
              \Prob^{(k)}(u_1)=\lambda_k^{-(l_1-l_2)}\Prob^{(k)}(u_2).
\end{equation}
This identity also holds when the two probabilities vanish.

For $I=\{0,\ldots,k-1\}$ define
\[
 M_h=\#\{i\in I:\ \exists j,\ k<j-i\le k+2h,\ W_i=W_j\}.
\]
For $1\le h\le k/2$ there is at most one such $j$ per $i$, since two of them would be less than $k$ steps apart.

\begin{prop}\label{prop:window}
For any stationary limit constructed above and $1\le h\le k/2$,
\begin{align}
 \Prob^{(k)}\{M_h>E_C(k)h^2\}&\le k^{-10},\label{eq:number}\\
 \Prob^{(k)}\{M_h>0\}&\le E_C(k)h/\sqrt k.\label{eq:presence}
\end{align}
Consequently $\Prob^{(k)}\{\exists j\in(k,k+2h]: W_j=W_0\}\le E_{C'}(k)h^3 k^{-3/2}$.
\end{prop}

\subsection{The relative frequencies of the two patterns}
A prescribed segment of $s\le k$ steps is self-avoiding. Count its complete short and long slots from Section~\ref{sub:patterns}, writing $a,b$ for their numbers. Fix $D>0$ and let $J=E_{C_2}(k)$ with $C_2$ sufficiently large. For $J^2\le s\le k$, except on an event of $\Prob^{(k)}$-probability at most $k^{-D}$,
\begin{equation}\label{eq:typ}
          a,b\ge \kappa s,\qquad |b-x^2 a|\le J\sqrt{s}.
\end{equation}

For the first assertion the exceptional words have critical weight at most $Ce^{-cs}$ by the pattern theorem. For the second, consider each shell containing a word of length $s$. Normalize the critical weights over \emph{all} its fillings. Each slot is independently long with probability $x^2/(1+x^2)$. There are at most $s$ slots and all fillings have length at most $3s$. Since $b-x^2a=(1+x^2)b-x^2(a+b)$, a binomial deviation bound gives exceptional critical weight at most
\[
                      2e^{-c'J^2}\sum_{j\le3s} c_j x^j .
\]
By \eqref{eq:cyl} and $\lambda_k^{-1}\le x$ both estimates cost at most a further factor $\exp(E_C(k))$ under $\Prob^{(k)}$. Apply \eqref{eq:count} and increase $C_2$ to get \eqref{eq:typ}. Henceforth take $D=30$, which allows us to impose the estimate on $O(k)$ prescribed segments at once.

\subsection{Detecting a return by delaying its first visit}
Here is a way to make a barely legal return easy to spot. Delay the first visit by $2h$ steps and leave the second visit where it was. The return is now forbidden. By looking for such violations we can tell where we changed the walk, even if we cannot tell which slots we changed. This is the idea behind \eqref{eq:number}.

\step{Where to make the changes}
Set $m=\lceil C_0h^2J^2\rceil$ for a sufficiently large absolute $C_0$. If $m>k/20$, the bound $M_h\le k$ suffices after increasing $C$ in \eqref{eq:number}. Otherwise divide $[0,k]$ from the left into blocks of $m$ steps, leaving a possible remainder. A full block with full neighbours on both sides may serve as a middle block. Count its initial time but exclude its final time. Only $O(m)$ times are left out. Group each middle block with its neighbours and sort the groups by the middle index modulo three. Within a class, the groups have disjoint interiors.

Fix one class. Read a legal word from time $0$ to time $2k+2h$, long enough to see all the returns under consideration. Call the word good if all left and right blocks satisfy \eqref{eq:typ}. Suppose $q$ groups have a middle block containing a time counted by $M_h$. Choose any subset of those $q$ groups.

\step{Changing the word}
In each selected group lengthen $h$ short slots in the left block and shorten $h$ long slots in the right block. The slots exist since $\kappa m\ge h$. The middle block visits the same vertices $2h$ steps later. Each group retains its endpoints and length, so every time and vertex outside the selected groups is unchanged. The first $k$ steps are still self-avoiding, since we have switched disjoint complete slots of that self-avoiding segment.

\pic{.94}{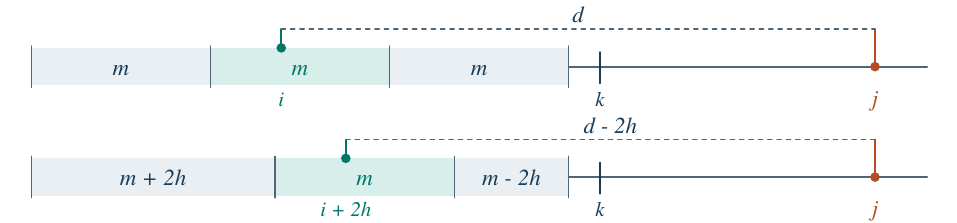}{fig:shift}{The same three blocks before and after switching. The middle block moves $2h$ steps later. The visit at $j>k$ stays fixed, so a lag $d\in(k,k+2h]$ falls to $d-2h\le k$.}

\step{Reading the selected groups from the output}
Forget for a moment which groups we selected. For each group look for a pair of visits to the same vertex at most $k$ steps apart, the first strictly inside the group and the second after time $k$. In a selected group an original witness $i,j$ becomes $i+2h,j$. The first time is still strictly inside the group since $2h<m$, and $0<j-i-2h\le k$. In an unselected group the earlier visit would be unchanged, and all visits after time $k$ are unchanged. Such a pair would therefore have been illegal to begin with. We now know which groups were selected and where to cut each of them into blocks of lengths $m+2h,m,m-2h$.

\step{Counting the possible inverses}
Let $a_l,b_l,a_r,b_r$ be the original short and long counts in the left and right blocks. There are $\binom{a_l}{h}\binom{b_r}{h}$ forward choices. To reverse a switch one must choose $h$ of the $b_l+h$ long slots on the left and $h$ of the $a_r+h$ short slots on the right. The counts before switching are determined by the output. Indeed, switching preserves every other slot, and a slot straddling an old block boundary still straddles the corresponding new boundary. Thus the ratio of the number of possible inverses to the number of forward choices is bounded by
\begin{equation}\label{eq:bin}
             \frac{\binom{b_l+h}{h}\binom{a_r+h}{h}}
             {\binom{a_l}{h}\binom{b_r}{h}}\le C_3 .
\end{equation}
To check the bound, for $0\le i<h$ use \eqref{eq:typ} to write
\[
   \frac{b_l+h-i}{a_l-i}=x^2+O(J/\sqrt m+h/m),\qquad
   \frac{a_r+h-i}{b_r-i}=x^{-2}+O(J/\sqrt m+h/m).
\]
One block contributes a factor close to $x^2$ at each choice, the other a factor close to its reciprocal. This is the second benefit of shortening on the right as we lengthen on the left. Besides keeping the total length fixed, we keep the logarithm of the product over $i$ bounded by $O(hJ/\sqrt m+h^2/m)=O(1)$.

\step{Summing over subsets}
At each selected group divide a total coefficient $\theta>0$ equally among its forward choices. Give an unselected group coefficient one and multiply across groups. A good input sends total coefficient $(1+\theta)^q$. An output receives at most one if $\theta C_3\le1$, since its selected subset is known and each selected group contributes at most $\theta C_3$ in the inverse sum.

The output splits into three self-avoiding segments of lengths $k,k,2h$. Only the first has changed. Thus the number of outputs is at most $c_k^2 c_{2h}$. Applying \eqref{eq:cyl} to the equal-length inputs gives
\[
 \E^{(k)}[\ind_{\{\text{good input}\}}(1+\theta)^q]
 \le \exp(E_C(k))\,\lambda_k^{-2k-2h}c_k^2c_{2h}
 \le\exp(E_{C'}(k)).
\]
By Markov's inequality, outside a set of probability at most $k^{-20}$, including the bad inputs, $q\le E_{C''}(k)$ for sufficiently large $C''$. Sum over the three classes. Each middle block contributes at most $m$ times and the omitted ends contribute $O(m)$. This proves \eqref{eq:number}.

\subsection{What can obstruct the reverse operation?}
To prove \eqref{eq:presence} we shall shorten a segment between two visits. It is easier to count the successful shortenings backwards. At first sight, lengthening looks safe. No two old visits get closer in time. But each lengthening introduces two new vertices, and the walk may already have visited one of them outside the segment.

Take a segment of length at most $k/2$. Lengthen some of its short slots, keeping the new length at most $k$. If the resulting word is illegal, then in the original word a vertex of some selected slot also occurred outside the segment at lag in $(k,k+C_4]$, where $C_4=2|\mathrm B|+2$.

Indeed, lags between old vertices cannot decrease, and the new segment is self-avoiding. A violation must pair a new vertex with an old one outside the segment. That old vertex was already in the interior of the box of the corresponding slot. If it occurred earlier, follow the original walk from it towards the slot. The step entering the slot's initial vertex comes from outside the box. An inside neighbour is already used by the pattern and a second visit at such short lag is forbidden. Thus there is a visit to the boundary before the slot. If the old vertex occurred later, argue in reverse from that end.

Every boundary vertex is visited in the slot. The two visits to the boundary vertex just found have original lag greater than $k$ by legality. Their lag is at most $k+C_4$, since the outside visit lies between the colliding old vertex and the slot, the new collision has lag at most $k$, and traversing the slot costs at most $|\mathrm B|$ steps. The outside visit must be outside the entire segment, since the original segment was self-avoiding. The argument used only one of the new vertices, so it applies however many slots we lengthen at once.

Call a short slot with such a witness \emph{obstructed}. Put $h_0=\lceil C_4/2\rceil$. For large $k$, \eqref{eq:number} and $M_{h_0}\le k$ imply $\E^{(k)}M_{h_0}\le E_C(k)$. The earlier times of all possible witnesses lie in a bounded number of translates of $I$, since we need only look $k+C_4$ steps to either side of the segment. Each pair can witness at most two slots, by disjointness within the segment. Stationarity therefore bounds the expected number of obstructed slots by $E_{C'}(k)$.

\subsection{A shortening experiment and the change in growth rate}
In a fixed segment of length $l=\lfloor k/4\rfloor$, choose $h$ long slots uniformly and shorten them. The experiment fails if there are too few long slots or if the resulting word is illegal. It suffices to consider $hJ/\sqrt k$ smaller than a fixed small constant. Outside this range \eqref{eq:presence} follows by increasing $C$.

For the reverse experiment take a segment of length $l-2h$ and write $a,b$ for its short and long counts. Let $\mathcal E$ be the fraction of $h$-subsets of its short slots whose lengthening is legal, with $\mathcal E=0$ if $a<h$. Keep $k$ exterior steps at each end in both experiments. These steps suffice to test legality, and the selected slots uniquely invert the operation. Each successful reverse choice produces a longer segment with $b+h$ long slots. In the forward experiment the particular choice of those $h$ slots has probability $1/\binom{b+h}{h}$. Summing over the exterior steps and all marked segments, \eqref{eq:localweights} gives
\begin{equation}\label{eq:shorten}
 \Prob^{(k)}\{\text{shortening succeeds}\}
   =\lambda_k^{-2h}\E^{(k)}
          \left[\mathcal E\,\frac{\binom ah}{\binom{b+h}h}\right].
\end{equation}
What makes this identity exact is that we can reverse each marked choice. The slots need not be independent under the stationary law.

Put $\delta_k=\log(\lambda_k/\mu)\le E_C(k)/k$. Let $\mathcal G$ be the event \eqref{eq:typ} for the shorter segment. On $\mathcal G$, each factor $(a-i)/(b+h-i)$ differs from $x^{-2}$ by a relative error of order $J/\sqrt k+h/k$. Since $\lambda_k^{-2}x^{-2}=e^{-2\delta_k}$,
\[
 \lambda_k^{-2h}\frac{\binom ah}{\binom{b+h}h}
     \ge\exp[-C h(J/\sqrt k+h/k+\delta_k)] .
\]
Also $a\ge ck$ on $\mathcal G$. Each obstructed slot is sampled with probability $h/a$. The preceding subsection and a union bound give
\[
               \E^{(k)}[(1-\mathcal E)\ind_{\mathcal G}]\le E_C(k)h/k .
\]
Keep only the nonnegative contribution from $\mathcal G$ in \eqref{eq:shorten}. Using $\Prob^{(k)}(\mathcal G^c)\le k^{-30}$ and $1-e^{-t}\le t$ bounds the failure probability by $E_C(k)h/\sqrt k$.

Partition $I$ into a bounded number of consecutive blocks of at most $l$ times. Start an experiment of length $l$ immediately after each block. If $i$ in that block witnesses a return at $j$, the experiment lies strictly between $i$ and $j$, since $2l<k$. Every shortening reduces the lag to at most $k$ and hence fails. Summing the failure probabilities proves \eqref{eq:presence}. Finally stationarity and \eqref{eq:number} give
\[
 k\,\Prob^{(k)}\{\exists j\in(k,k+2h]:W_j=W_0\}
  =\E^{(k)} M_h\le E_C(k)h^2 \Prob^{(k)}\{M_h>0\}+k^{-9}.
\]
This proves Proposition~\ref{prop:window}. In particular, bipartiteness gives $\Prob^{(k)}(W_{k+2}=W_0)\le k^{-3/2}E_C(k)$ for $h=1$.

\step{From a return probability to growth constants}
Put $p=\Prob^{(k)}(M_h>0)$. If $0<p<1/4$, choose $r=\lfloor1/(2p)\rfloor$. In a stationary word of length $rk$, group possible starting times of returns into $r$ intervals of $k$ times each. By a union bound the word is legal for memory $k+2h$ with probability at least $1-rp\ge1/2$. The cylinder estimate \eqref{eq:cyl} limits the mass of each such word and \eqref{eq:memory} bounds their number. Thus
\[
 \tfrac12 e^{-E_C(k)}\lambda_k^{rk}
          \le w_{k+2h}(rk)
          \le e^{E_{C'}(k)}\lambda_{k+2h}^{rk}.
\]
Take logarithms and use $r\ge1/(4p)$. For $p=0$ let $r$ be arbitrarily large. For $p\ge1/4$ use $\delta_k\le E_C(k)/k$ directly. In all three cases,
\[
          \log(\lambda_k/\lambda_{k+2h})
            \le E_C(k)\frac p k\le E_{C'}(k)\frac h{k^{3/2}} .
\]
This completes the proof of Theorem~\ref{main:memory}.

\section{Discussion: Towards exact counting asymptotics}\label{sec:discuss}
How far is the counting estimate from the predicted asymptotic? By Theorem~\ref{main:count}, $f(n)$ grows more slowly than every positive power of $n$. The next natural goal is $f(n)=O(\log n)$, which would give a polynomial upper bound on $c_n/\mu^n$. We describe one way the finite-memory problem could lead to such a bound. We then return to the two arms of a walk to ask what would determine the leading term itself.

\begin{prop}[A sufficient condition for a polynomial bound]\label{prop:cond}
Suppose that for some fixed $a>1$ and all sufficiently large even $k$,
\[
                         \log(\lambda_k/\mu)=O(k^{-a}).
\]
Then there are constants $C,D$ such that $c_n\le C\mu^n(n+1)^D$ for every $n$.
\end{prop}
\begin{proof}
Let $h_j$ count strict upper half-plane walks, with $h_0=1$, and put $G(N)=\max_{0\le j\le N}\log(h_jx^j)$. Take $R\ge E_{C'}(k)$ as in \eqref{eq:captail} and $m=\lceil kR\rceil$. We claim
\begin{equation}\label{eq:iter}
                   G(N)\le N\delta_k+G(m)+\log(m+1)+C .
\end{equation}
Consider $m<n\le N$. Read a half-plane walk backwards from its free end and cut at the first support time $i$, if one exists. Suppose the next $k$ steps stay at or above the level at $i$. All earlier vertices must then lie strictly above that level. Otherwise take an earlier vertex of minimum height among those before $i$. The path from it through $i$ and for the next $k$ steps never goes below it, giving an earlier support time. For downward support reflect the argument. Thus read back from the cut, the cap is a strict half-plane walk or its reflection.

The remaining $j=n-i\ge k$ steps have support at the cut and at the original half-plane boundary. They admit at most $2\lambda_k^{j+1}$ choices by Section~\ref{sec:mem}. Their critical weight is at most $2\lambda_k e^{N\delta_k}$, which also covers an empty remainder. Caps of length at most $m$ have total critical weight at most $2(m+1)e^{G(m)}$. Longer caps, including a whole walk without support, are covered by \eqref{eq:captail}. Multiplication and taking logarithms prove \eqref{eq:iter}.

Take $k$ even and within two of $N^{1/a}$, and put $R=E_{C'}(k)$. By hypothesis $N\delta_k=O(1)$. For fixed $1/a<\beta<1$ we have $m\le N^\beta$ eventually. Hence
\[
              G(N)\le G(\lfloor N^\beta\rfloor)+O(\log N).
\]
On iteration the costs are bounded by a constant times $\log N\sum_{j\ge0}\beta^j$. Thus $G(N)=O(\log N)$. Splitting an ordinary walk at the first minimum as in Section~\ref{sec:red} costs at most $n+1$ choices of time and one extra step. This proves the assertion.
\end{proof}

The hypothesis of Proposition~\ref{prop:cond} remains open. Formula \eqref{eq:pressure} bounds the change in the growth constant when we add two steps of memory. To use \eqref{eq:iter} we need to bound the entire remaining gap between $\lambda_k$ and $\mu$. Even a polynomial bound would leave both the exponent and the amplitude to be determined. The following identity places both in a single avoidance probability.

\begin{prop}[Two arms of equal length]\label{prop:q}
Let $q_n$ be the probability that two independent uniform $n$-step self-avoiding walks meet only at their common origin. For $\alpha\in\mathbb R$ and $A>0$, along the full sequence of integers,
\[
        c_n\sim A\mu^n n^\alpha
       \quad\Longleftrightarrow\quad
        n^\alpha q_n\longrightarrow 2^\alpha/A .
\]
\end{prop}
\begin{proof}
Reverse the first walk, append the second and translate the starting point to the origin. Mutual avoidance gives a self-avoiding walk of length $2n$. Cutting at the midpoint inverts the map. Thus $q_n=c_{2n}/c_n^2$, proving the forward implication.

Conversely, iterating $\log q_n=f(2n)-2f(n)$ gives
\[
 f(n)=2^{-m}f(2^mn)-\sum_{j=0}^{m-1}2^{-j-1}\log q_{2^jn}.
\]
For fixed $n$ the first term tends to zero as $m\to\infty$, since $f(l)=o(l)$. If $l^\alpha q_l\to Q>0$, write $\log q_l=\log Q-\alpha\log l+\epsilon_l$. The error in the resulting infinite sum is bounded by $\sup_{l\ge n}|\epsilon_l|\to0$. Since $\sum_{j\ge0}2^{-j-1}=\sum_{j\ge0}j2^{-j-1}=1$, we obtain
\[
            f(n)=\alpha\log n+\alpha\log2-\log Q+o(1).
\]
Taking $Q=2^\alpha/A$ proves the converse.
\end{proof}

\begin{samepage}
We began with a mark on the highest row of a walk. Even after erasing the mark, we knew that the two branches had shared a supporting line. At the midpoint of a general walk there need be no such line. The two arms must still avoid each other. By Proposition~\ref{prop:q}, the question is now whether $n^{11/32}q_n$ tends to the same finite, strictly positive limit along both parity classes. Neither a logarithmic estimate nor the two-step ratio limit settles this question.\par
\end{samepage}

\end{document}